\documentclass[12pt,a4paper]{amsart}
\usepackage[a4paper,margin=1in]{geometry}
\usepackage[T1]{fontenc}
\usepackage{lmodern}
\usepackage{amsmath,amssymb,amsthm,mathtools}
\usepackage{microtype,booktabs,indentfirst}
\usepackage{mathrsfs}
\usepackage{xcolor}
\usepackage[hidelinks,bookmarksnumbered=true]{hyperref}
\usepackage{orcidlink}
\definecolor{MathCorrectionBlue}{HTML}{0054C4}

\newif\ifshowrevisions
\hypersetup{pdftitle={Isoperimetric inequalities for the first Robin eigenvalue with negative boundary parameter}}
\allowdisplaybreaks[2]

\numberwithin{equation}{section}
\newtheorem{theorem}{Theorem}[section]
\newtheorem{proposition}[theorem]{Proposition}
\newtheorem{lemma}[theorem]{Lemma}
\newtheorem{corollary}[theorem]{Corollary}

\theoremstyle{definition}
\newtheorem{definition}[theorem]{Definition}
\newtheorem{remark}[theorem]{Remark}

\newtheorem{thmx}{Theorem}% intro
\newtheorem{corx}[thmx]{Corollary}% intro
\title[Isoperimetric inequalities for the first Robin eigenvalue]{Isoperimetric inequalities for the first Robin eigenvalue with negative boundary parameter}

\date{}

\begin{document}
\author[D. Bucur]{Dorin Bucur\ \orcidlink{0000-0002-8331-8481}}
\address{Universit\'{e} Savoie Mont Blanc, CNRS  UMR 5127, Laboratoire de Math\'{e}matiques,  Campus Scientifique, 73376 Le-Bourget-Du-Lac, France}
\email{dorin.bucur@univ-savoie.fr}
\author[G. Dai]{Guowei Dai\ }
\address{School of Mathematical Sciences, Dalian University of Technology, Dalian 116024, P.R. China}
\email{daiguowei@dlut.edu.cn}
\author[V. Ferone]{Vincenzo Ferone\ \orcidlink{0000-0003-0997-8390}}
\address{Dipartimento di Matematica e Applicazioni ``R. Caccioppoli'', Universit\`a di Napoli Federico II, Complesso Universitario Monte S. Angelo, Via Cintia, 80126 Napoli, Italy}
\email{ferone@unina.it}
\author[P. Freitas]{Pedro Freitas\ \orcidlink{0000-0002-2007-5259}}
\address{Grupo de F\'{\i}sica Matem\'{a}tica, Instituto Superior T\'{e}cnico, Universidade de Lisboa, Av. Rovisco Pais, 1049-001 Lisboa, Portugal}
\email{pedrodefreitas@tecnico.ulisboa.pt}
\author[R. S. Laugesen]{Richard Laugesen\ \orcidlink{0000-0003-1106-7203}}
\address{University of Illinois, Urbana, IL 61801, U.S.A.}
\email{laugesen@illinois.edu}
\author[V. Lotoreichik]{Vladimir Lotoreichik\ \orcidlink{0000-0003-1739-3819}}
\address{Department of Mathematics, Faculty of Nuclear Sciences and Physical Engineering, Czech Technical University in Prague, Trojanova 13, 120 00, Prague, Czech Republic}
\email{vladimir.lotoreichik@fjfi.cvut.cz}
\author[C. Nitsch]{Carlo Nitsch\ \orcidlink{0000-0001-6673-9332}}
\address{Dipartimento di Matematica e Applicazioni ``R. Caccioppoli'', Universit\`a di Napoli Federico II, Complesso Universitario Monte S. Angelo, Via Cintia, 80126 Napoli, Italy}
\email{c.nitsch@unina.it}
\author[C. Trombetti]{Cristina Trombetti\ \orcidlink{0000-0001-8466-9905}}
\address{Dipartimento di Matematica e Applicazioni ``R. Caccioppoli'', Universit\`a di Napoli Federico II, Complesso Universitario Monte S. Angelo, Via Cintia, 80126 Napoli, Italy}
\email{cristina@unina.it}
\author[L. Zhao]{Lan Zhao\ }
\address{School of Mathematical Sciences, Dalian University of Technology, Dalian 116024, P.R. China}
\email{zhaolan@mail.dlut.edu.cn}

\ifshowrevisions
% \begin{center}
%   {\small\sffamily\revisionink New and revised passages are shown in burgundy.}
% \end{center}
\fi
\begin{abstract}
For every dimension $d\ge 2$ and negative boundary parameter $\alpha$, we prove that the ball uniquely maximises the first Robin eigenvalue among bounded Lipschitz open sets under a fixed perimeter constraint, up to translations. Moreover, we obtain an explicit lower bound for the eigenvalue deficit in terms of the volume deficit. The same estimate
holds for the relaxed Robin problem on sets of finite perimeter and positive finite volume. Under $P(E)\le c$, every maximiser coincides almost everywhere with a ball of perimeter $c$. We sharpen the deficit estimate when the least enclosing perimeter is smaller than the prescribed perimeter and obtain stability in the Fraenkel asymmetry. As a consequence, we establish Bareket's fixed-volume isoperimetric conjecture at weak, but explicit, coupling.
\end{abstract}
\maketitle

\markboth{D. BUCUR ET AL.}{ISOPERIMETRIC INEQUALITIES FOR THE FIRST ROBIN EIGENVALUE}


\section{Introduction}\label{sec:intro}
\subsection*{Background and motivation.}

The study of extremal domains of eigenvalues of the Laplace operator under a volume restriction is a classical topic in spectral geometry, related to the classical geometric isoperimetric problem stating that the ball minimises boundary area among sets of fixed volume. This connection was first noticed by Lord Rayleigh in 1877 in his book \emph{The Theory of Sound}, where he proposed a spectral analogue, namely, that the disk has the lowest fundamental frequency among membranes with a fixed boundary and a given area~\cite{Rayleigh}. In mathematical terms this translates into a minimisation problem for the first Dirichlet eigenvalue of the Laplacian. The problem, which is simple to state, took almost half a century to be solved. This was achieved in the 1920s, when Faber and Krahn independently established the planar result and subsequently Krahn extended it to higher dimensions~\cite{Faber,Krahn,Krahn1926}.

In the Neumann case, Szeg\H{o}~\cite{S54} and Weinberger~\cite{W56} showed that the ball maximises the first positive eigenvalue among simply connected planar domains and for general domains in arbitrary dimensions, respectively.

In this paper we are interested in the first eigenvalue of the Robin Laplacian, namely,
\begin{equation}\label{main-equation}
	\begin{cases}
		-\Delta u=\lambda u &\text{in }\Omega,\\
		\partial_\nu u+\alpha u=0 &\text{on }\partial\Omega,
	\end{cases}
\end{equation}
where $\Omega\subset\mathbb R^d$ ($d\geq2$) is a nonempty bounded open set with Lipschitz boundary,
$\nu$ is its outward unit normal, and $\alpha$ is a real parameter. In the case of positive $\alpha$, Bossel in the planar case~\cite{Bossel} and later Daners in any dimension~\cite{DanersFK} proved the Robin analogue of the Rayleigh--Faber--Krahn inequality, that is, for a prescribed volume, the ball minimises the first eigenvalue $\lambda_{1}$ of the problem above. As $\alpha$ goes through zero (the Neumann problem) the situation changes drastically. To understand why this is, we begin by noting that the variational formulation corresponding to~\eqref{main-equation} is of the form
\begin{equation*}
 \lambda_1^{\alpha}\left(\Omega\right)
 =\inf_{\substack{w\in H^1\left(\Omega\right)\\w\ne0}}
 \frac{\displaystyle\int_\Omega|\nabla w|^2\,\mathrm{d}x
            +\alpha\int_{\partial\Omega}|w|^2\,\mathrm{d}S}
      {\displaystyle\int_\Omega |w|^2\,\mathrm{d}x}.
\end{equation*}
Using the constant as a test function we see that, for negative $\alpha$, $\lambda_{1}$ now becomes negative. With a little more effort we see that the interesting natural problem now is, like in the Neumann problem, one of {\it maximising} $\lambda_{1}$. This case was considered by Bareket in 1977~\cite{Bareket}, who conjectured that in this range ``[f]or all domains $D$ of a given area $A(D)$ the circle yields the maximum value of $\lambda_{1}$ of~[\eqref{main-equation}].'' This was shown to be false for general domains by Freitas and Krej\v{c}i\v{r}\'{i}k~\cite{FK}, who proved that, in every dimension $d\ge2$, there exist spherical shells whose first Robin eigenvalue is larger than that of the ball of the same volume, provided $\alpha$ is sufficiently negative. In the same paper, they proved that for planar $C^2$  domains of fixed area the disk is the global maximiser for sufficiently small (negative) $\alpha$~\cite[Theorem~2]{FK}; see also~\cite{FNT} for local maximality of balls in higher dimensions. Global maximality of the equal-volume ball at weak coupling for general domains in every dimension was posed as part of Conjecture~1 of Antunes, Freitas and Krej\v{c}i\v{r}\'{i}k~\cite{AFK}, and
recently proved for convex domains by Gavitone, Krej\v{c}i\v{r}\'{i}k and Paoli~\cite{GKP}.

For planar $C^2$ domains, Antunes, Freitas and Krej\v{c}i\v{r}\'{i}k~\cite[Theorem~2]{AFK} showed that the disk of the same perimeter maximises the first Robin eigenvalue with a negative boundary parameter, without any further restrictions on the domain. In that paper, they also formulated the higher-dimensional analogue~\cite[Conjecture~4]{AFK}. The problem in higher dimensions also appears
as Open Problem~4.35 in the review paper by Bucur, Freitas and Kennedy~\cite{BFK}. Subsequently, Bucur, Ferone, Nitsch and Trombetti~\cite{BFNT} proved the result for convex sets in every dimension and extended it to Lipschitz domains obtained by removing closed interior sets from a convex
domain. Under a lower bound on mean curvature, Vikulova~\cite[Theorem~2]{Vik} obtained the result for certain smooth nonconvex domains, including a class of domains of revolution in dimension three. For convex domains, quantitative estimates were obtained by Cito and La Manna~\cite{CL} and by Amato, Gentile and Masiello~\cite{AGM}.
The three-dimensional case of the conjecture has again been stated in the recent review~\cite[Section~5.4, Open Problem~4]{Krej}.

\subsection*{Main results.}
Write $P\left(\Omega\right)$ and $|\Omega|$ for the perimeter and volume of the set $\Omega$, respectively. Denote by \(B_R\) the ball centred at the origin with radius $R$, and let $\omega_d=|B_1|$ and $s_d=|\mathbb S^{d-1}|=d\omega_d$. Our first result is a proof that the ball does indeed maximise the first Robin eigenvalue under a perimeter restriction, including a quantitative estimate of the difference.
\begin{thmx}\label{thm:main}
Let \(d\ge 2\), \(\alpha<0\), and let \(\Omega\subset\mathbb R^d\) be a nonempty bounded Lipschitz open set. Choose \(R>0\) such that \(P(B_R)=P(\Omega)\). Write \(\lambda_1^\alpha(B_R)=-k^2\) with \(k>0\), and let \(u(r)\) denote the positive radial first eigenfunction on \(B_R\) normalised by \(u(R)=1\). Then
\begin{equation}\label{eq:quantitative}
 \lambda_1^{\alpha}\left(B_R\right)-\lambda_1^{\alpha}\left(\Omega\right)
 \ge \left(k^2-\alpha^2\right)u\left(0\right)^2
        \left(\frac{|B_R|}{|\Omega|}-1\right) \geq 0,
\end{equation}
with equality if and only if $\Omega$ is a translate of $B_R$. In particular,
$\lambda_1^{\alpha}\left(\Omega\right)\le\lambda_1^{\alpha}\left(B_R\right)$. 
\end{thmx}
\begin{remark}
The proof does, in fact, yield a stronger estimate when an enclosure of $\Omega$ has smaller perimeter. Define $R_*$ by
\[
 P(B_{R_*})=\min\{P(F): F\supseteq\Omega,\quad
                  F\text{ bounded and of finite perimeter}\}.
\]
The minimum exists by Proposition~\ref{prop:hull} below. We have $0<R_*\le R$. More precisely, we shall prove
\begin{equation}\label{eq:sharper}
 \lambda_1^\alpha(B_R)-\lambda_1^\alpha(\Omega)
 \ge (k^2-\alpha^2)\left(\frac{u(0)}{u(R_*)}\right)^2
          \left(\frac{|B_R|}{|\Omega|}-1\right).
\end{equation}
Here $u$ and $k$ still belong to $B_R$. As $u$ is strictly increasing,
the coefficient in~\eqref{eq:sharper} is strictly larger than that in
\eqref{eq:quantitative} whenever $R_*<R$.
\end{remark}
\begin{remark}
Theorem~\ref{thm:main} assumes that $\Omega$ is a bounded open set
with Lipschitz boundary. Our proof also applies to measurable sets
of finite perimeter and positive finite volume, giving the same
quantitative estimate when the Robin boundary integral is taken over
the reduced boundary. This extension allows us to answer a question
of Bucur, Ferone, Nitsch and Trombetti. In~\cite[Proposition~4.1]{BFNT},
they proved that the relaxed first Robin eigenvalue has a maximiser
under the constraint $P(E)\le c$ and then asked whether the constraint
is saturated. Corollary~\ref{cor:relaxed-perimeter} shows that every
maximiser satisfies $P(E)=c$ and coincides, up to a set of measure
zero, with a translate of the ball of perimeter $c$.
\end{remark}

As a consequence of the quantitative deficit in~\eqref{eq:quantitative},
we establish Bareket's conjecture under a fixed volume constraint when
$|\alpha|$ is small, without any convexity or topological assumption on
the domain.
\begin{corx}\label{cor:bareket-weak}
Let $d\ge2$, and let $\Omega\subset\mathbb R^d$ be a nonempty bounded
Lipschitz open set. Let $\rho>0$ be such that $|B_\rho|=|\Omega|$. Then, for
every $\alpha<0$ satisfying $-\alpha\rho\le1/10$, we have
\begin{equation}\label{eq:bareket-quantitative}
 \lambda_1^\alpha(B_\rho)-\lambda_1^\alpha(\Omega)
 \ge\frac{d|\alpha|}{4\rho}
    \left(\frac{P(\Omega)}{P(B_\rho)}-1\right).
\end{equation}
In particular, $\lambda_1^\alpha(\Omega)\le\lambda_1^\alpha(B_\rho)$,
with equality if and only if $\Omega$ is a translate of $B_\rho$. The
same estimate holds for the relaxed eigenvalue
$\widetilde\lambda_1^\alpha(E)$, defined in~\eqref{eq:relaxed}, of any measurable set
$E\subset\mathbb R^d$ of finite perimeter with $|E|=|B_\rho|$, with
equality if and only if $E$ coincides with a translate of $B_\rho$ up to
a set of measure zero.
\end{corx}

\subsection*{Difficulties, strategy and contributions.}
For convex domains, the approach of Bucur, Ferone, Nitsch and
Trombetti~\cite{BFNT} consists in building a test function on $\Omega$
from the radial eigenfunction of the ball $B_R$ with the same perimeter,
by replacing the distance to the boundary of the ball by the distance to
$\partial\Omega$. In order to estimate the energy of this function, they
then use the Aleksandrov--Fenchel inequality to show that the perimeter of
each inner parallel set
$\Omega_t=\{x\in\Omega:\operatorname{dist}(x,\partial\Omega)>t\}$, which is
again convex, is bounded from above by that of the corresponding inner
parallel ball $B_{R-t}$. For nonconvex domains, however, the inner
parallel sets need no longer be convex, and the perimeter comparison may
fail altogether. A simple example is given by the annulus
$\Omega=\{x\in\mathbb R^2:a<|x|<b\}$, for which $R=a+b$ and
\[
P\left(\Omega_t\right)
=2\pi\left(a+t\right)+2\pi\left(b-t\right)
=P\left(\Omega\right)
\qquad\text{for }0<t<\frac{b-a}{2}.
\]
Thus the perimeter of the inner parallel sets of the annulus remains
constant as $t$ increases, while that of the inner parallel disks
$B_{R-t}$ decreases by $2\pi t$. The same phenomenon occurs in every
dimension. For the spherical shell $S=B_b\setminus\overline B_a$, with
$0<a<b$, the radius of the ball with the same perimeter satisfies
$R^{d-1}=a^{d-1}+b^{d-1}$, and at depth $0<t<(b-a)/2$ the inner parallel
set $S_t$ is the shell with radii $a+t$ and $b-t$. Hence
\[
 \left.\frac{\mathrm d}{\mathrm dt}\right|_{t=0^+}
     \bigl(P(S_t)-P(B_{R-t})\bigr)
  =(d-1)s_d\bigl(R^{d-2}-b^{d-2}+a^{d-2}\bigr)>0,
\]
and so $P(S_t)>P(B_{R-t})$ for small positive $t$. Note, however, that in
this example the ball $B_b$ contains $S$ and has strictly smaller
perimeter.

This suggests replacing $\Omega$ by an enclosure of least perimeter, which
is precisely what we do. More precisely, we use the strictly outward
minimising hull $\Omega^*$ of $\Omega$. This hull was used by Huisken and
Ilmanen~\cite{HI} in their study of weak inverse mean curvature flow, and
Fogagnolo and Mazzieri~\cite{FM} later showed that it has the largest
volume among all enclosures of $\Omega$ with least perimeter. The key
geometric observation is that the inner parallel sets of $\Omega^*$ are
again outward minimising. This allows us to use a capacitary
Brunn--Minkowski inequality to show that their perimeters are bounded by
those of the corresponding inner parallel balls -- in
Appendix~\ref{sec:curvature} we give a second proof of this estimate,
based instead on the extended Minkowski inequality. Our test function is
then built from the distance to $\partial\Omega^*$ and the radial
eigenfunction of $B_R$, the latter now restricted to the ball $B_{R_*}$
with the same perimeter as $\Omega^*$. The coarea formula, together with
the inner parallel estimate, controls its energy on $\Omega^*$, while the
minimality of $P(\Omega^*)$ controls the Robin boundary term once the test
function is restricted to $\Omega$. Finally, the difference between the two
radii $R_*$ and $R$ is accounted for by integrating $\Delta\log u$ over
the annulus $B_R\setminus\overline B_{R_*}$, and this is what produces the
improvement~\eqref{eq:sharper} when $R_*<R$, as happens for the shell
above.

Passing from a fixed perimeter to a fixed volume constraint presents an
additional difficulty. If $|\Omega|=|B_\rho|$ and $\Omega$ is not a ball,
the isoperimetric inequality forces the radius $R$ of the ball with the
same perimeter as $\Omega$ to satisfy $R>\rho$. However, for fixed
$\alpha<0$ the function $s\mapsto\lambda_1^\alpha(B_s)$ is strictly
increasing, so that $\lambda_1^\alpha(B_R)>\lambda_1^\alpha(B_\rho)$, and
the inequality $\lambda_1^\alpha(\Omega)\le\lambda_1^\alpha(B_R)$ points in
the wrong direction. This is not merely a technical issue since, as was
mentioned above, spherical shells eventually exceed the ball of the same
volume when $|\alpha|$ is large~\cite{FK}, so that no fixed-volume
inequality can hold for general domains in that regime. Moreover,
prescribing $|\Omega|$ leaves $P(\Omega)$, and hence $R$, unbounded, while
the factor $u(0)^2$ in~\eqref{eq:quantitative} decays exponentially as
$|\alpha|R$ becomes large.

To prove Corollary~\ref{cor:bareket-weak} we thus split the argument
according to the size of the isoperimetric ratio
$P(\Omega)/P(B_\rho)=(R/\rho)^{d-1}$. Whenever this ratio exceeds
$1+2|\alpha|\rho/d$, the constant test function already gives
$\lambda_1^\alpha(\Omega)<\lambda_1^\alpha(B_\rho)$. In the complementary,
near-isoperimetric, regime $R$ is automatically close to $\rho$, and so
$|\alpha|R$ is small whenever $|\alpha|\rho$ is small. Rescaling the
radial eigenfunction of $B_\rho$ to $B_R$ then bounds the increase
$\lambda_1^\alpha(B_R)-\lambda_1^\alpha(B_\rho)$ by
$(d|\alpha|/R)(1+O(|\alpha|\rho))(R/\rho-1)$, while the volume-deficit
term in~\eqref{eq:quantitative} is at least
$(d|\alpha|/R)(1-O(|\alpha|R))((R/\rho)^d-1)$. Since
$(R/\rho)^d-1>d(R/\rho-1)$, the dimensional factor $d\ge2$ ensures that the
latter dominates. The same argument also yields quantitative stability at
fixed volume, both in terms of the perimeter deficit and of the Fraenkel
asymmetry. Taken together, our results thus resolve Conjecture~4 and the
weak-coupling part of Conjecture~1 of Antunes, Freitas and
Krej\v{c}i\v{r}\'{i}k~\cite{AFK}.

The structure of the paper is as follows. In Section~\ref{sec:hull} we
collect the necessary background on sets of finite perimeter and on
outward minimising hulls, prove the inner parallel estimate for the hull
and derive the properties of the radial eigenfunction of the ball which
will be needed. Section~\ref{sec:transfer} contains the proof of
Theorem~\ref{thm:main}, together with its extension to sets of finite
perimeter. In Section~\ref{sec:consequences} we derive two consequences of
the quantitative estimate, namely, its behaviour at weak coupling and a
stability result in terms of the Fraenkel asymmetry. Corollary~\ref{cor:bareket-weak} is proved in
Section~\ref{sec:bareket}, where we also obtain stability at fixed volume.
Finally, in Appendix~\ref{sec:curvature} we give a second proof of the
inner parallel estimate, based on curvature bounds for smooth level sets,
which does not rely on the capacitary Brunn--Minkowski inequality.

\subsection*{Declaration of AI usage}
\par\medskip
\indent The basic key idea of the paper is an adaptation of the method used in the previous work of several authors to build a test function from the eigenfunction of the ball, depending on the distance to the boundary. This adaptation, generated by AI models and without substantial human assistance, brings the (already known) concept of outward minimising sets into the proof. In this way, it is possible to bound the perimeter of each inner parallel set of a least-perimeter enclosure by that of the corresponding inner ball. As a consequence of the quantitative version of the result, and again without substantial human assistance, it is possible to derive a proof of Bareket's conjecture for certain explicit intervals of the boundary parameter.

The purpose of presenting these proofs is to put on record what we believe to be an important milestone in the study of this and similar problems, while at the same time illustrating the potential importance of the concept of outward minimising sets in the area of spectral optimisation. We do not consider the proofs presented here to belong to any of the present authors but rather to a community who had been working on these two conjectures, and is imperfectly represented in the list of authors of this manuscript. AI models also assisted with the integration of different versions of the proofs. This version has been substantially edited and rewritten by the authors, who agree with the current content.

\section{Preliminaries}\label{sec:hull}

In this section we collect the background material and the auxiliary
results needed for the proof of Theorem~\ref{thm:main}. After recalling
some basic facts about the first Robin eigenvalue and about sets of
finite perimeter, we introduce the strictly outward minimising hull and
study its inner parallel sets, whose perimeters we compare with those of
balls in Proposition~\ref{prop:inner}. We then derive the properties of
the radial eigenfunction of the ball that will be used in the sequel.
Since $\alpha<0$ throughout, it will be convenient to write
$\beta=-\alpha>0$.

\subsection{The first Robin eigenvalue}
Let $\Omega$ be a bounded Lipschitz open set. The trace operator from
$H^1(\Omega)$ into $L^2(\partial\Omega)$ is compact, and this implies that
for every $\varepsilon>0$ there exists a constant $C_{\varepsilon,\Omega}$
such that
\begin{equation}\label{eq:trace}
 \|w\|_{L^2(\partial\Omega)}^2
 \le\varepsilon\|\nabla w\|_{L^2(\Omega)}^2+
 C_{\varepsilon,\Omega}\|w\|_{L^2(\Omega)}^2
 \qquad\text{for all }w\in H^1(\Omega).
\end{equation}
Indeed, if this were not the case for some $\varepsilon>0$, there would
exist a sequence of functions with unit trace norm, bounded gradients and
$L^2(\Omega)$ norms converging to zero. A subsequence would then converge
weakly to zero in $H^1(\Omega)$ and, by compactness of the trace, strongly
to zero in $L^2(\partial\Omega)$, which is impossible. Taking
$\varepsilon<1/\beta$ in~\eqref{eq:trace} shows that the Rayleigh quotient
defining $\lambda_1^\alpha(\Omega)$ is bounded from below, and also that
minimising sequences normalised in $L^2(\Omega)$ are bounded in
$H^1(\Omega)$. Compactness in $L^2(\Omega)$ and in $L^2(\partial\Omega)$,
together with the weak lower semicontinuity of the Dirichlet integral,
then shows that the infimum is attained. We refer to~\cite{BFK} for these
and other properties of the Robin problem. In what follows, we shall
mostly use the variational characterisation of $\lambda_1^\alpha(\Omega)$
given in the Introduction, which bounds it from above by the Rayleigh
quotient of any nonzero test function in $H^1(\Omega)$.

\subsection{Functions of bounded variation and sets of finite perimeter}
We shall use standard notation and results on functions of bounded
variation and sets of finite perimeter, for which we refer
to~\cite{AFP}. Given an open set $U\subseteq\mathbb R^d$, a function
$w\in L^1(U)$ is of bounded variation in $U$ if its distributional
gradient $Dw$ is a finite $\mathbb R^d$-valued Radon measure on $U$, that is,
if
\[
 \int_U \varphi\cdot\mathrm dDw
 =-\int_U w\,\operatorname{div}\varphi\,\mathrm dx
 \qquad\text{for every }\varphi\in C_c^1(U;\mathbb R^d).
\]
We then write $w\in BV(U)$, and denote by $|Dw|$ the total variation
measure of $Dw$. For a Lipschitz function $w$ we have
$Dw=\nabla w\,\mathrm dx$, where $\nabla w$ is the gradient of $w$, which
exists almost everywhere by Rademacher's theorem~\cite{EG}.

The perimeter in $U$ of a measurable set $E\subseteq\mathbb R^d$, whose
characteristic function we denote by $\mathbf 1_E$, is defined by
\[
 P(E;U)=\sup\left\{\int_E\operatorname{div}\varphi\,\mathrm dx:
 \varphi\in C_c^1(U;\mathbb R^d),\ |\varphi|\le1\right\}.
\]
When this quantity is finite, $E$ is said to have finite perimeter in $U$,
and then $P(E;U)=|D\mathbf 1_E|(U)$. We write $P(E)=P(E;\mathbb R^d)$. The
perimeter is lower semicontinuous with respect to convergence of
characteristic functions in $L^1_{\mathrm{loc}}$, and it satisfies the
lattice inequality
\begin{equation}\label{eq:lattice}
 P(E\cap F)+P(E\cup F)\le P(E)+P(F).
\end{equation}
We shall also make constant use of the isoperimetric inequality: if
$|E|=|B_\rho|$, then $P(E)\ge P(B_\rho)$, with equality if and only if $E$
coincides with a ball up to a set of measure zero.

The reduced boundary $\partial^*E$ of a set $E$ of finite perimeter
consists of those points $x\in\operatorname{supp}|D\mathbf 1_E|$ for which
the limit
\[
 \nu_E(x)=-\lim_{r\rightarrow0}
 \frac{D\mathbf 1_E(B_r(x))}{|D\mathbf 1_E|(B_r(x))}
\]
exists and has length one, and $\nu_E$ is then called the measure
theoretic outward unit normal to $E$. Denoting by $\mathcal H^{d-1}$ the
$(d-1)$-dimensional Hausdorff measure, De Giorgi's structure
theorem~\cite{AFP} states that, for every Borel set
$B\subseteq\mathbb R^d$,
\[
 D\mathbf 1_E(B)=-\int_{B\cap\partial^*E}\nu_E\,\mathrm d\mathcal H^{d-1}
 \qquad\text{and}\qquad
 |D\mathbf 1_E|(B)=\mathcal H^{d-1}(B\cap\partial^*E).
\]
If $E$ is a bounded Lipschitz open set, $\nu_E$ coincides with the usual
outward unit normal, and $P(E)$ is the surface measure of $\partial E$.
Finally, the measure theoretic interior of $E$ is the set of its points of
density one,
\[
 E^{\left(1\right)}
 =\left\{x\in\mathbb R^d:
 \lim_{r\rightarrow0}\frac{\left|E\cap B_r\left(x\right)\right|}
 {\left|B_r\left(x\right)\right|}=1\right\},
\]
which, by Lebesgue's density theorem, differs from $E$ by a set of measure
zero.

We shall also need two identities for functions of bounded variation.
If $w\in BV(U)$ and $g$ is a bounded Lipschitz function on $U$, then
\begin{equation}\label{eq:product}
 D(gw)=g\,Dw+w\nabla g\,\mathrm dx,
\end{equation}
while the coarea formula~\cite[Theorem~3.40]{AFP} states that
\begin{equation}\label{eq:bv-coarea}
 |Dw|(B)=\int_{-\infty}^{\infty}P(\{x\in U:w(x)>s\};B)\,\mathrm ds
\end{equation}
for every Borel set $B\subseteq U$. In particular, the superlevel sets of
$w$ have finite perimeter in $U$ for almost every $s$, and if $0\le w\le1$
the integral reduces to $0<s<1$. By approximation with simple functions,
\eqref{eq:bv-coarea} also yields
\[
 \int_U h\,\mathrm d|Dw|
 =\int_{-\infty}^{\infty}\int_U h\,\mathrm d|D\mathbf 1_{\{w>s\}}|\,\mathrm ds
\]
for every bounded Borel function $h$ on $U$.

\subsection{Strictly outward minimising hulls}
We now recall the notions from~\cite{FM} which we shall need. Throughout,
inclusions between sets of finite perimeter are understood up to sets of
measure zero.

\begin{definition}[Outward and strictly outward minimising sets]
A bounded set $E$ of finite perimeter is \emph{outward minimising} if
$P(E)\le P(F)$ for every bounded set $F$ of finite perimeter containing
$E$. It is \emph{strictly outward minimising} if, in addition, $P(F)=P(E)$
implies $|F\setminus E|=0$ for every such $F$.
\end{definition}

\begin{definition}[Least area problem with obstacle]
Let $\Omega$ be a bounded set of finite perimeter. A bounded set $E$ of
finite perimeter containing $\Omega$ solves the \emph{least area problem
with obstacle $\Omega$} if
\[
 P(E)=\inf\{P(F): F\text{ is bounded and has finite perimeter},
                  \ |\Omega\setminus F|=0\}.
\]
We shall then also say that $E$ is a \emph{least-perimeter enclosure} of
$\Omega$. A solution is called a \emph{maximal volume solution} if it has
the largest volume among all solutions.
\end{definition}

\begin{definition}[Strictly outward minimising hull]
Let $\Omega$ be a bounded measurable set of finite perimeter. If $E$ has
least volume among the bounded strictly outward minimising sets
containing $\Omega$, then $E^{(1)}$ is called the \emph{strictly outward
minimising hull} of $\Omega$, and is denoted by $\Omega^*$.
\end{definition}

The facts about the hull which we shall use are collected in the
following proposition, which follows
from~\cite[Proposition~2.5 and Theorem~2.18]{FM}. The
exhaustion by strictly outward minimising sets required there is provided
by the concentric balls $B_j$, $j\in\mathbb N$. Indeed, if $F$ contains $B_j$
and $|F\setminus B_j|>0$, then the isoperimetric inequality gives
$P(F)>P(B_j)$.

\begin{proposition}\label{prop:hull}
Let $\Omega\subset\mathbb R^d$ be a bounded measurable set of finite
perimeter and positive volume. Then the hull $\Omega^*$ exists and is a
bounded open maximal volume solution of the least area problem with
obstacle $\Omega$. In particular,
\begin{equation}\label{eq:hull-minimality}
 P(\Omega^*)=\min\{P(F):F\text{ is bounded and has finite perimeter},
                       \ |\Omega\setminus F|=0\}\le P(\Omega).
\end{equation}
\end{proposition}

By definition, $\Omega^*$ coincides with the set of its points of density
one, that is, $\Omega^*=(\Omega^*)^{(1)}$. If $\Omega$ is open, this implies
that the inclusion $\Omega\subseteq\Omega^*$ holds pointwise. Indeed, every
point of $\Omega$ is the centre of a ball contained in $\Omega$, and thus
filled by $\Omega^*$ up to a set of measure zero, so that it is a point of
density one of $\Omega^*$.

\subsection{Inner parallel sets of the hull}\label{sec:inner}
From now on, $\Omega$ denotes a bounded measurable set of finite perimeter
and positive volume. We define the distance to the complement of the hull
and its superlevel sets by
\[
 \delta\left(x\right)=\operatorname{dist}\left(x,(\Omega^*)^c\right)
 \qquad\text{and}\qquad
 \Omega_t^*=\left\{x\in\mathbb R^d:\delta\left(x\right)>t\right\},
 \qquad t\ge0,
\]
so that $\delta=0$ on $(\Omega^*)^c$ and, since $\Omega^*$ is open,
$\Omega_0^*=\Omega^*$. The function $\delta$ is Lipschitz with constant one.
Indeed, given $x,y\in\mathbb R^d$ and $z\in(\Omega^*)^c$, we have
$\delta(y)\le|y-z|\le|x-y|+|x-z|$, and taking the infimum over $z$ yields
$\delta(y)-\delta(x)\le|x-y|$. We also set
\[
 A\left(t\right)=P\left(\Omega_t^*\right)\qquad\text{and}\qquad
 R_*=\left(\frac{P\left(\Omega^*\right)}{s_d}\right)^{1/(d-1)},
\]
so that $B_{R_*}$ is the ball with the same perimeter as the hull, and
$A(0)=P(B_{R_*})$.

The following lemma, which shows that the inner parallel sets of the hull
are themselves outward minimising, is the key geometric ingredient of our
approach.

\begin{lemma}\label{lem:hull-erosion}
For every $t>0$, the set $\Omega_t^*$ has finite perimeter and is outward
minimising. Consequently, $A$ is nonincreasing and right-continuous on
$[0,\infty)$, with $A(t)\le P(\Omega^*)$. Moreover, $|\nabla\delta|=1$
almost everywhere in $\Omega^*$, and $|\{\delta=t\}|=0$ for every $t>0$.
\end{lemma}

\begin{proof}
We begin with the statements about $\delta$. Given $x\in\Omega^*$, let
$y\in(\Omega^*)^c$ be a nearest point to $x$, and put $e=(x-y)/\delta(x)$.
For $0\le s\le\delta(x)$ we have $x-se-y=(\delta(x)-s)e$, and thus
$\delta(x-se)\le\delta(x)-s$, while the reverse inequality follows from
the Lipschitz bound. Hence
\begin{equation}\label{eq:segment}
 \delta(x-se)=\delta(x)-s\qquad(0\le s\le\delta(x)).
\end{equation}
If $\delta$ is differentiable at $x$, this gives $\nabla\delta(x)\cdot e=1$,
which, together with $|\nabla\delta(x)|\le1$, yields $\nabla\delta(x)=e$.
Since $\delta$ is differentiable almost everywhere, we conclude that
$|\nabla\delta|=1$ almost everywhere in $\Omega^*$. Applying the coarea
formula to $\delta$ with the weight $\mathbf 1_{\{\delta=t\}}$ then shows
that $\int_{\{\delta=t\}}|\nabla\delta|\,\mathrm dx=0$, and so each level set
$\{\delta=t\}$ with $t>0$ has measure zero.

Fix now $t>0$. Since $(\Omega^*)^c$ is closed, we have $\delta(x)\ge t$ if
and only if $B_t(x)\subseteq\Omega^*$, that is,
\[
\left\{x\in\mathbb R^d:\delta\left(x\right)\geq t\right\}
=\left\{x\in\mathbb R^d:B_t\left(x\right)\subseteq \Omega^*\right\}
=\bigcap_{z\in B_t\left(0\right)}\left(\Omega^*-z\right).
\]
Let $Q$ be a countable dense subset of $B_t(0)$ and set
$F=\bigcap_{q\in Q}(\Omega^*-q)$. Each translate $\Omega^*-q$ is again
strictly outward minimising, and we first show that $F$ is outward
minimising. To this end, let $K$ be a bounded outward minimising set and
$G$ a bounded set of finite perimeter. Since $G\cup K$ contains $K$, the
lattice inequality~\eqref{eq:lattice} yields
\[
 P(G\cap K)\le P(G)+P(K)-P(G\cup K)\le P(G).
\]
Enumerating $Q$ and applying this inequality successively to the first
$j$ translates, we obtain a decreasing sequence of sets whose perimeters
are bounded by $P(G)$, and which converges to $G\cap F$ in $L^1$. By lower
semicontinuity, $P(G\cap F)\le P(G)$. Taking $G$ to be a large ball shows
that $P(F)<\infty$, while taking $G$ to be any bounded set of finite
perimeter containing $F$ shows that $F$ is outward minimising.

It remains to show that $F$ coincides with $\Omega_t^*$ up to a set of
measure zero. The identity above gives $\{\delta\ge t\}\subseteq F$, and
for the reverse inclusion we consider the function
\[
h\left(z\right)=|F|-\int_F\mathbf 1_{\Omega^*}(x+z)\,\mathrm{d}x,
\qquad z\in\mathbb R^d.
\]
For every $q\in Q$ we have $F\subseteq\Omega^*-q$, and hence $h(q)=0$.
Since translations are continuous in $L^1(\mathbb R^d)$, the function $h$ is
continuous, and by density of $Q$ it vanishes on $B_t(0)$. By Fubini's
theorem we thus have
\[
0=\int_{B_t\left(0\right)}h\left(z\right)\,\mathrm{d}z
=\int_F\left|B_t\left(x\right)\setminus \Omega^*\right|\,\mathrm{d}x,
\]
and so $|B_t(x)\setminus\Omega^*|=0$ for almost every $x\in F$. For each
such $x$, every point of $B_t(x)$ is the centre of small balls contained in
$B_t(x)$, and is thus a point of density one of $\Omega^*$. Since
$\Omega^*=(\Omega^*)^{(1)}$, this gives $B_t(x)\subseteq\Omega^*$, that is,
$\delta(x)\ge t$. Consequently, $F$ coincides with $\{\delta\ge t\}$ up to a
set of measure zero and, as $|\{\delta=t\}|=0$, also with $\Omega_t^*$.
This proves that $\Omega_t^*$ has finite perimeter and is outward
minimising.

Finally, for $0<s<t$ we have $\Omega_t^*\subseteq\Omega_s^*\subseteq\Omega^*$,
and outward minimality gives $A(t)\le A(s)\le P(\Omega^*)$. As
$\varepsilon\downarrow0$, the sets $\Omega^*_{t+\varepsilon}$ increase to
$\Omega^*_t$, and lower semicontinuity yields
$A(t)\le\liminf_{\varepsilon\downarrow0}A(t+\varepsilon)$, while
monotonicity gives the reverse inequality for the upper limit. This
proves right continuity, also at $t=0$.
\end{proof}

As a consequence of Lemma~\ref{lem:hull-erosion}, the coarea formula takes
a particularly simple form on the hull.

\begin{lemma}\label{lem:coarea}
For every bounded Borel function $h$ on $\left[0,\infty\right)$,
\begin{equation}\label{eq:hull-weighted-coarea}
 \int_{\Omega^*} h\left(\delta\left(x\right)\right)\,\mathrm{d}x
 =\int_0^\infty h\left(t\right)A\left(t\right)\,\mathrm{d}t .
\end{equation}
\end{lemma}

\begin{proof}
We apply the weighted form of the coarea formula~\eqref{eq:bv-coarea} to
$\delta$, with weight $h(\delta)$. Since $|\nabla\delta|=1$ almost
everywhere in $\Omega^*$, while $\nabla\delta=0$ almost everywhere on
$(\Omega^*)^c$, the left-hand side of~\eqref{eq:hull-weighted-coarea}
equals $\int_{\mathbb R^d}h(\delta)\,\mathrm d|D\delta|$. On the other hand,
for $t>0$ the measure $|D\mathbf 1_{\Omega_t^*}|$ is concentrated on the
topological boundary of $\Omega_t^*$, which is contained in
$\{\delta=t\}$, and so
$\int h(\delta)\,\mathrm d|D\mathbf 1_{\Omega^*_t}|=h(t)A(t)$.
\end{proof}

We can now compare the perimeters of the inner parallel sets of the hull
with those of the corresponding balls. For convex domains, this estimate
was obtained in~\cite{BFNT} as a consequence of the Aleksandrov--Fenchel
inequality and, as the examples in the Introduction show, it may fail for
the inner parallel sets of $\Omega$ itself when $\Omega$ is not convex.
Here we use instead the Brunn--Minkowski inequality for $p$-capacity,
combined with the limit as $p\to1$. An independent proof, based on the
extended Minkowski inequality, is given in Appendix~\ref{sec:curvature}.

\begin{proposition}\label{prop:inner}
For every $t\ge0$ we have
\begin{equation}\label{eq:sharp-inner-perimeter}
 P\left(\Omega_t^*\right)\le s_d \left(R_*-t\right)_+^{d-1},
 \qquad \left(r\right)_+=\max\left\{r,0\right\}.
\end{equation}
In particular, $\delta\left(x\right)\le R_*$ for every $x$. Equality holds
in~\eqref{eq:sharp-inner-perimeter} for every $t$ if $\Omega^*$ is a ball.
\end{proposition}

\begin{proof}
For $t=0$ the inequality is the definition of $R_*$, while if $\Omega_t^*$
is empty there is nothing to prove. We thus fix $t>0$ such that
$\Omega_t^*\neq\varnothing$, and let $0<s<t$. Since the distance from
$\overline{\Omega_t^*}$ to $(\Omega^*)^c$ is at least $t>s$, we may choose
smooth bounded open sets $U$ and $V$ such that
\[
\overline{\Omega_t^*}\subset U,\qquad
\overline U+\overline B_s\subset V,\qquad
\overline V\subset \Omega^*,
\]
where $+$ denotes Minkowski addition.

For $1<p<d$ and a compact set $K\subset\mathbb R^d$, we consider the
variational $p$-capacity
\[
 \operatorname{cap}_p(K)=\inf\left\{\int_{\mathbb R^d}|\nabla w|^p\,\mathrm dx:
      w\in C_c^\infty(\mathbb R^d),\ w\ge1\ \text{on }K\right\},
\]
which is monotone with respect to inclusion and homogeneous of degree
$d-p$. Since $\overline U$ need not be convex, we use the
Brunn--Minkowski inequality for arbitrary nonempty compact sets due to
Akman~\cite[Theorem~A(a)]{Akman}. Together with monotonicity, this yields
\begin{align*}
	\operatorname{cap}_p(\overline V)^{1/(d-p)}
	\ge
	\operatorname{cap}_p
	(\overline U+\overline B_s)^{1/(d-p)}
	\ge
	\operatorname{cap}_p(\overline U)^{1/(d-p)}
	+\operatorname{cap}_p(\overline B_s)^{1/(d-p)}.
\end{align*}
By a result of Fogagnolo and Mazzieri~\cite[Theorem~1.2]{FM}, for every
smooth bounded open set $W$ we have
\[
\lim_{p\rightarrow1}\operatorname{cap}_p(\overline W)
=P\left(W^*\right).
\]
Applying this to $V$, $U$ and $B_s$, and using the fact that a ball is its
own strictly outward minimising hull, we obtain
\[
P\left(V^*\right)^{1/(d-1)}
\ge P\left(U^*\right)^{1/(d-1)}
+P\left(B_s\right)^{1/(d-1)}.
\]

It remains to compare these hulls with $\Omega_t^*$ and $\Omega^*$. Since
$U^*$ contains $\Omega_t^*$, which is outward minimising by
Lemma~\ref{lem:hull-erosion}, we have $P(\Omega_t^*)\le P(U^*)$. On the
other hand, $\Omega^*$ contains $V$ and is thus admissible in the least
area problem with obstacle $V$, so that $P(V^*)\le P(\Omega^*)$. Combining
these inequalities with $P(B_s)=s_ds^{d-1}$, we obtain
\[
P\left(\Omega_t^*\right)^{1/(d-1)}+s_d^{1/(d-1)}s
\le P\left(\Omega^*\right)^{1/(d-1)}
=s_d^{1/(d-1)}R_*,
\]
and letting $s\to t$ yields
\[
P\left(\Omega_t^*\right)^{1/(d-1)}
\le s_d^{1/(d-1)}\left(R_*-t\right).
\]
Since $\Omega_t^*$ is a nonempty open set, it has positive volume, and so
$P(\Omega_t^*)>0$ by the isoperimetric inequality. The last estimate thus
implies $t<R_*$, and raising both sides to the power $d-1$
proves~\eqref{eq:sharp-inner-perimeter}. We have also shown that
$\Omega_t^*$ is empty for $t\ge R_*$, that is, $\delta\le R_*$. Finally, if
$\Omega^*$ is a ball, its inner parallel set at depth $0\le t<R_*$ is the
concentric ball of radius $R_*-t$, and equality holds at every depth.
\end{proof}

\subsection{The radial eigenfunction on the ball}\label{sec:ball}
We now derive the properties of the first eigenfunction on the ball which
will be needed below. Instead of working with Bessel functions, it will
be convenient to represent the radial eigenfunction as a spherical average
of exponentials.

\begin{lemma}\label{lemma:ball}
With the notation of Theorem~\ref{thm:main}, the function $u$ is strictly
increasing on $\left(0,R\right]$, $u\left(0\right)>0$ and $k>\beta$. In
addition,
\begin{equation}\label{k2-alpha2}
	\left(k^2-\alpha^2\right)|B_R|\le \beta P\left(B_R\right)
\end{equation}
and
\begin{equation}\label{eq:ball-log-bound}
	0\le \frac{u'\left(r\right)}{u\left(r\right)}\le \beta \qquad (0\le r\le R).
\end{equation}
Moreover, the function $q=u'/u$ is strictly increasing on $[0,R]$ and, for
$0<r\le R$,
\begin{equation}\label{eq:annular}
 \beta P(B_R)-q(r)P(B_r)
 \ge (k^2-\alpha^2)(|B_R|-|B_r|).
\end{equation}
Finally, for fixed $\alpha<0$, the function $R\mapsto\lambda_1^\alpha(B_R)$
is strictly increasing.
\end{lemma}

\begin{proof}
Let $\sigma$ denote the normalised surface measure on $\mathbb S^{d-1}$
and, for $z\ge0$, define
\begin{equation}\label{eq:moment}
 M(z)=\int_{\mathbb S^{d-1}}e^{z\omega_1}\,\mathrm d\sigma(\omega)
 \qquad\text{and}\qquad \ell(z)=\frac{M'(z)}{M(z)}.
\end{equation}
By the classical Poisson integral representation~\cite[(10.32.2)]{olvmax}, the spherical average $M$ is a normalised modified Bessel function,
\[
  M(z)=\Gamma(d/2)\left(\frac{2}{z}\right)^{\!d/2-1}I_{d/2-1}(z)
  \qquad(z>0),
\]
with $M(0)=1$ by continuity. The function $\ell(z)$ is the mean of $\omega_1$ with respect to the
probability measure $\mathrm d\sigma_z=e^{z\omega_1}\,\mathrm d\sigma/M(z)$,
and differentiation yields
\[
 \ell'(z)=\int_{\mathbb S^{d-1}}(\omega_1-\ell(z))^2\,\mathrm d\sigma_z>0,
\]
since $\omega_1$ is not constant almost everywhere. By symmetry $\ell(0)=0$,
and so $0<\ell(z)<1$ for $z>0$.

For $\kappa>0$ and $\omega\in\mathbb S^{d-1}$, the function
$x\mapsto e^{\kappa\omega\cdot x}$ satisfies $\Delta w=\kappa^2w$. By
rotational invariance, the average of these functions over
$\omega\in\mathbb S^{d-1}$ is $M(\kappa|x|)$, which thus satisfies the same
equation. Its logarithmic radial derivative at $|x|=R$ equals
$\kappa\ell(\kappa R)$, which increases strictly from zero to infinity with
$\kappa$, since $\ell$ is increasing and $\ell(\kappa R)\ge\ell(1)>0$ for
$\kappa R\ge1$. We may thus choose the unique $\kappa$ for which this
derivative equals $\beta$ and put $\Phi(x)=M(\kappa|x|)/M(\kappa R)$, so that
$\Phi=1$ and $\partial_\nu\Phi=\beta\Phi$ on $\partial B_R$. Given
$w\in H^1(B_R)$, writing $w=\Phi\,(w/\Phi)$, expanding $|\nabla w|^2$ and
integrating by parts, we obtain the ground state identity
\begin{equation}\label{eq:ground-state}
 \int_{B_R}(|\nabla w|^2+\kappa^2 w^2)\,\mathrm dx
 -\beta\int_{\partial B_R}w^2\,\mathrm dS
 =\int_{B_R}\Phi^2|\nabla(w/\Phi)|^2\,\mathrm dx .
\end{equation}
This holds first for smooth $w$, and then for every $w\in H^1(B_R)$ by
density, since $\Phi$ and $1/\Phi$ are smooth on $\overline B_R$. The
right-hand side vanishes precisely when $w$ is a multiple of $\Phi$, and
so the Rayleigh quotient on $B_R$ is minimised by $\Phi$, with minimum value
$-\kappa^2$. Hence $\kappa=k$ and
\begin{equation}\label{eq:radial-representation}
 u(s)=\frac{M(ks)}{M(kR)},\qquad q(s)=k\ell(ks),\qquad
 0=q(0)<q(s)\le q(R)=\beta<k\quad(0<s\le R).
\end{equation}
In particular, $u(0)>0$, $u'(0)=0$ and $q$ is strictly increasing, which
proves the first assertions together with~\eqref{eq:ball-log-bound}.
Moreover, for fixed $\kappa$ the quantity $\kappa\ell(\kappa R)$ increases
strictly with $R$, and so the solution $k$ of $k\ell(kR)=\beta$ decreases
strictly with $R$. Thus $\lambda_1^\alpha(B_R)=-k^2$ increases strictly
with $R$, in agreement with~\cite[Theorem~5]{AFK}.

Finally, on $B_R$ the radial function $u$ satisfies
$\Delta\log u=k^2-|\nabla\log u|^2\ge k^2-\beta^2$,
by~\eqref{eq:ball-log-bound}. Integrating over $B_R\setminus\overline B_r$
yields
\[
 q(R)P(B_R)-q(r)P(B_r)
   =\int_r^R \bigl(k^2-q(s)^2\bigr)P(B_s)\,\mathrm ds,
\]
which, since $q(R)=\beta$, proves~\eqref{eq:annular}. Letting
$r\downarrow0$ gives~\eqref{k2-alpha2}.
\end{proof}

\section{Proof of Theorem~\ref{thm:main}}\label{sec:transfer}

In this section we prove Theorem~\ref{thm:main}, together with its
extension to sets of finite perimeter. As explained in the Introduction,
the test function is obtained by composing the radial eigenfunction of
$B_R$ with the distance to the boundary of the hull $\Omega^*$, after
restricting the radial variable to the ball $B_{R_*}$ with the same
perimeter as $\Omega^*$. Its energy on $\Omega^*$ is estimated in
Lemma~\ref{lem:tr-hullenergy} by means of the coarea formula and
Proposition~\ref{prop:inner}, while Lemma~\ref{lem:tr-weight} relates the
boundary integrals over $\partial\Omega^*$ and $\partial\Omega$, using the
minimality of $P(\Omega^*)$. The proof is then completed by combining these
two estimates with a pointwise inequality on $\Omega^*\setminus\Omega$ and
with~\eqref{eq:annular}, which accounts for the difference between $R_*$
and $R$.

\subsection{The test function and its energy on the hull}
Let $\Omega$ be as in Theorem~\ref{thm:main}. Since the notation would
otherwise become rather heavy, we write
\[
 D=\Omega^*,\quad r=R_*,\quad P_s=P(B_s),\quad W_s=|B_s|,
 \qquad b=k^2-\alpha^2>0 .
\]
By~\eqref{eq:hull-minimality} we have $P_r=P(D)\le P(\Omega)=P_R$, and so
$0<r\le R$. We keep the eigenfunction $u$ of $B_R$, but restrict its radial
variable to $[0,r]$ and normalise it at $r$. More precisely, we set
\begin{equation}\label{eq:tr-c}
 m_0=\frac{u(0)}{u(r)},\qquad
 C_*=b m_0^2\qquad\text{and}\qquad C_{\alpha,R}=b u(0)^2,
\end{equation}
and note that $C_{\alpha,R}\le C_*$, since $u(r)\le u(R)=1$, and that
$C_{\alpha,R}$ depends only on $d$, $\alpha$ and $R$. For $t\ge0$ and
$x\in\mathbb R^d$ we then define
\begin{equation}\label{eq:trial}
 f(t)=\frac{u((r-t)_+)}{u(r)},\qquad
 v(x)=f(\delta(x))\qquad\text{and}\qquad G(t)=f'(t)^2+k^2 f(t)^2 .
\end{equation}
Since $u'(0)=0$, the function $f$ is continuously differentiable on
$[0,\infty)$, with bounded derivative, and so $v$ is Lipschitz. As $u$ is
strictly increasing, we have $m_0\le v\le1$, with $v=1$ on $(\Omega^*)^c$
and $v<1$ in $\Omega^*$. In particular, the restriction of $v$ to $\Omega$
is a nonzero function in $H^1(\Omega)$, and this will be our test
function. For a measurable set $U\subseteq\Omega^*$ we write
\[
 I\left(U\right)=\int_U\left(|\nabla v|^2+k^2v^2\right)\,\mathrm{d}x ,
\]
and note that, since $|\nabla\delta|=1$ almost everywhere in $\Omega^*$, the
integrand equals $G(\delta)$ almost everywhere in $\Omega^*$.

\begin{lemma}\label{lem:tr-hullenergy}
The energy of $v$ on the hull satisfies
\begin{equation}\label{eq:tr-hullenergy}
 \beta P_r-I(D)\ge
      P_r\bigl(\beta-q(r)\bigr)+k^2m_0^2(W_r-|D|),
 \qquad q=u'/u .
\end{equation}
\end{lemma}

\begin{proof}
By Lemma~\ref{lem:coarea}, and since $A(t)=0$ for $t\ge r$ by
Proposition~\ref{prop:inner}, we have
\[
 I(D)=\int_0^r G(t)A(t)\,\mathrm dt\qquad\text{and}\qquad
 |D|=\int_0^r A(t)\,\mathrm dt.
\]
The same construction on the ball $B_r$, whose distance to the complement
is $r-|x|$, yields the function $w(x)=u(|x|)/u(r)$. Since $\Delta w=k^2w$ in
$B_r$, while $w=1$ and $\partial_\nu w=q(r)$ on $\partial B_r$, integration
by parts and the coarea formula on the ball give
\[
 \int_0^r G(t)P_{r-t}\,\mathrm dt
  =\int_{B_r}(|\nabla w|^2+k^2w^2)\,\mathrm dx
  =P_r q(r).
\]
By Proposition~\ref{prop:inner} we have $P_{r-t}-A(t)\ge0$ for $0<t<r$
and, since $G\ge k^2f^2\ge k^2m_0^2$, subtracting the two energy identities
yields
\[
 P_rq(r)-I(D)
 =\int_0^r G(t)(P_{r-t}-A(t))\,\mathrm dt
 \ge k^2m_0^2\int_0^r(P_{r-t}-A(t))\,\mathrm dt
 =k^2m_0^2(W_r-|D|).
\]
Adding $P_r(\beta-q(r))$ to both sides proves~\eqref{eq:tr-hullenergy}.
\end{proof}

\subsection{Transfer of the boundary integral}
In order to estimate the Rayleigh quotient of $v$ on $\Omega$, we also need
to control the Robin boundary term on $\partial\Omega$ and, since
$\alpha<0$, this requires a lower bound for
$\int_{\partial\Omega}v^2\,\mathrm dS$. This is where the minimality of the
perimeter of the hull comes into play. We shall prove a slightly more
general weighted inequality which also applies to reduced boundaries of
sets of finite perimeter, and which will be used again in
Section~\ref{sec:relaxed}. For a set $F$ of finite perimeter we write
$\mu_F=|D\mathbf 1_F|$, so that $\mu_F$ is the surface measure on $\partial F$
when $F$ is a bounded Lipschitz open set.

\begin{lemma}\label{lem:tr-weight}
Let $E$ and $H$ be bounded sets of finite perimeter such that
$E\subseteq H$ up to a set of measure zero, and assume that $H$ is a
least-perimeter enclosure of $E$. Then, for every nonnegative bounded
Lipschitz function $a$ on $\mathbb R^d$,
\begin{equation}\label{eq:general-transfer}
 \int a\,\mathrm d\mu_H\le
 \int a\,\mathrm d\mu_E+\int_{H\setminus E}|\nabla a|\,\mathrm dx .
\end{equation}
In particular, taking $E=\Omega$ and $H=D$, the function $v$ satisfies
\begin{equation}\label{eq:tr-weight}
 P\left(\Omega^*\right)+m_0^2\left(P\left(\Omega\right)-P\left(\Omega^*\right)\right)
 \le\int_{\partial\Omega}v^2\,\mathrm{d}S
    +\int_{\Omega^*\setminus\Omega}|\nabla(v^2)|\,\mathrm{d}x .
\end{equation}
\end{lemma}

\begin{proof}
Since both sides of~\eqref{eq:general-transfer} are homogeneous in $a$, we
may assume that $0\le a\le1$. Define
\[
 Z=(1-a)\mathbf 1_H+a\mathbf 1_E.
\]
Then $Z=1$ on $E$, $Z=1-a$ on $H\setminus E$ and $Z=0$ outside $H$, so that,
for $0<s<1$, the set $\{Z>s\}$ contains $E$ and is contained in $H$, up to
sets of measure zero. By the coarea formula~\eqref{eq:bv-coarea} and the
minimality of $P(H)$, we thus have
\[
 |DZ|(\mathbb R^d)=\int_0^1P(\{Z>s\})\,\mathrm ds\ge P(H).
\]
On the other hand, the product rule~\eqref{eq:product} gives
\[
 DZ=(1-a)D\mathbf 1_H+aD\mathbf 1_E
            -\mathbf 1_{H\setminus E}\nabla a\,\mathrm dx ,
\]
and so
\[
 P(H)\le|DZ|(\mathbb R^d)\le\int(1-a)\,\mathrm d\mu_H+\int a\,\mathrm d\mu_E
 +\int_{H\setminus E}|\nabla a|\,\mathrm dx.
\]
Since $P(H)=\int\mathrm d\mu_H$, this is~\eqref{eq:general-transfer}.

To prove~\eqref{eq:tr-weight}, we use the nonnegative weight
$a=v^2-m_0^2$. As $D$ is open, the measure $\mu_D$ is supported on
$\partial D\subseteq D^c$, where $v=1$, and so~\eqref{eq:general-transfer}
becomes
\[
 (1-m_0^2)P(D)
 \le\int_{\partial\Omega}v^2\,\mathrm dS-m_0^2 P(\Omega)
      +\int_{D\setminus\Omega}|\nabla(v^2)|\,\mathrm dx ,
\]
which is~\eqref{eq:tr-weight}. Note that subtracting $m_0^2$ from $v^2$
allows us to retain the difference between the two perimeters, which will
be needed when $r<R$.
\end{proof}

\subsection{Proof of Theorem~\ref{thm:main}}
We first estimate the contribution of the region $\Omega^*\setminus\Omega$.
Since $v>0$, we have $|\nabla(v^2)|=2v|\nabla v|$ almost everywhere, and so
\[
 |\nabla v|^2+k^2v^2+\alpha|\nabla(v^2)|
 =(|\nabla v|-\beta v)^2+(k^2-\alpha^2)v^2\ge C_*
\]
almost everywhere, where we used $v\ge m_0$. Integrating over
$\Omega^*\setminus\Omega$ yields
\begin{equation}\label{eq:tr-loss}
 I\left(\Omega^*\setminus\Omega\right)+\alpha\int_{\Omega^*\setminus\Omega}|\nabla(v^2)|\,\mathrm{d}x
 \ge C_*\left(|\Omega^*|-|\Omega|\right).
\end{equation}
We now multiply~\eqref{eq:tr-weight} by $\beta$ and subtract $I(\Omega)$.
Writing $I(\Omega)=I(D)-I(D\setminus\Omega)$, we obtain
\begin{align*}
 \beta\int_{\partial\Omega}v^2\,\mathrm{d}S-I\left(\Omega\right)
 &\ge \beta P_r-I(D)+\beta m_0^2\left(P_R-P_r\right)\\
 &\quad+ I\left(D\setminus\Omega\right)
          +\alpha\int_{D\setminus\Omega}|\nabla(v^2)|\,\mathrm{d}x ,
\end{align*}
and estimating the first two terms on the right-hand side by
Lemma~\ref{lem:tr-hullenergy}, and the last two by~\eqref{eq:tr-loss}, we
are led to
\begin{align}
 \beta\int_{\partial\Omega}v^2\,\mathrm dS-I(\Omega)
 &\ge k^2m_0^2(W_r-|D|)+C_*(|D|-|\Omega|) \notag\\
 &\quad+P_r(\beta-q(r))+\beta m_0^2(P_R-P_r).
 \label{eq:three-parts}
\end{align}
The last two terms account for the difference between the radii $r$ and
$R$. Indeed, since $q(r)\le\beta$ and $m_0\le1$, the annular
estimate~\eqref{eq:annular} yields
\begin{align*}
 P_r(\beta-q(r))+\beta m_0^2(P_R-P_r)
 &\ge m_0^2\bigl(\beta P_R-P_r q(r)\bigr)\\
 &\ge C_*(W_R-W_r).
\end{align*}
On the other hand, $W_r\ge|D|$ by the isoperimetric inequality, since
$P(D)=P_r$, and $k^2m_0^2\ge C_*$. Inserting these estimates
in~\eqref{eq:three-parts}, we obtain
\begin{equation}\label{eq:shifted-final}
 \beta\int_{\partial\Omega}v^2\,\mathrm dS-I(\Omega)
 \ge C_*\bigl(|B_R|-|\Omega|\bigr),
\end{equation}
where the right-hand side is nonnegative by the isoperimetric inequality,
since $P(\Omega)=P(B_R)$.

We may now conclude. Using $v$ as a test function for
$\lambda_1^\alpha(\Omega)$, recalling that $\lambda_1^\alpha(B_R)=-k^2$ and
noting that $0<\int_\Omega v^2\,\mathrm dx<|\Omega|$, we obtain
\begin{align*}
 \lambda_1^{\alpha}\left(B_R\right)-\lambda_1^{\alpha}\left(\Omega\right)
 &\ge -k^2-
 \frac{\displaystyle\int_\Omega|\nabla v|^2\,\mathrm{d}x+
       \alpha\int_{\partial\Omega}v^2\,\mathrm{d}S}
      {\displaystyle\int_\Omega v^2\,\mathrm{d}x}\\
 &=\frac{\displaystyle \beta\int_{\partial\Omega}v^2\,\mathrm{d}S-I\left(\Omega\right)}
         {\displaystyle\int_\Omega v^2\,\mathrm{d}x}
 \ge C_*\left(\frac{|B_R|}{|\Omega|}-1\right),
\end{align*}
which is~\eqref{eq:sharper}. Since $C_*\ge C_{\alpha,R}$,
inequality~\eqref{eq:quantitative} follows.

It remains to discuss the case of equality. If $|\Omega|<|B_R|$, the
right-hand side of~\eqref{eq:shifted-final} is positive and, since
$\int_\Omega v^2\,\mathrm dx<|\Omega|$, the last inequality above is
strict. Both inequalities in~\eqref{eq:quantitative} are then strict and,
in particular, $\lambda_1^\alpha(\Omega)<\lambda_1^\alpha(B_R)$. If, on the
other hand, $|\Omega|=|B_R|$, the equality case of the isoperimetric
inequality shows that $|\Omega\mathbin{\triangle}(x_0+B_R)|=0$ for some
$x_0$. Two open sets which coincide up to a set of measure zero have the
same closure, and every Lipschitz open set $U$ satisfies
$U=\operatorname{int}(\overline{U})$. Hence
\[
\Omega
=\operatorname{int}(\overline{\Omega})
=\operatorname{int}(\overline{x_0+B_R})
=x_0+B_R .
\]
The converse follows from translation invariance.

\subsection{The relaxed problem}\label{sec:relaxed}
We now extend Theorem~\ref{thm:main} to sets of finite perimeter, and show
that every maximiser under the constraint $P(E)\le c$ satisfies $P(E)=c$.
For a measurable set $E$ of finite perimeter with $0<|E|<\infty$, we use
the relaxed Robin eigenvalue introduced in~\cite[equation~(4.3)]{BFNT},
namely,
\begin{equation}\label{eq:relaxed}
 \widetilde\lambda_1^\alpha(E)
 =\inf_{\substack{w\in H^1(\mathbb R^d)\\ w|_E \neq 0}}
 \frac{\displaystyle\int_E |\nabla w|^2\,\mathrm dx
       +\alpha\int_{\partial^*E} w^2\,\mathrm d\mathcal H^{d-1}}
      {\displaystyle\int_E w^2\,\mathrm dx},
\end{equation}
where $w$ is taken to be its precise representative on $\partial^*E$. We
allow the value $-\infty$, which occurs if the infimum is unbounded from
below or if some admissible function has infinite boundary integral. On a
bounded Lipschitz open set, the extension and trace theorems for Sobolev
functions show that $\widetilde\lambda_1^\alpha$ coincides with the usual
first Robin eigenvalue.

\begin{corollary}\label{cor:relaxed-perimeter}
Let $d\ge2$, $\alpha<0$, and let $E\subset\mathbb R^d$ have finite
perimeter and $0<|E|<\infty$. Let $R>0$ be such that $P(B_R)=P(E)$, and
let $k$ and $u$ be as in Theorem~\ref{thm:main}. Then
\[
 \lambda_1^\alpha(B_R)-\widetilde\lambda_1^\alpha(E)
 \ge (k^2-\alpha^2)u(0)^2
       \left(\frac{|B_R|}{|E|}-1\right).
\]
If $E$ has a bounded representative, the estimate also holds with
$u(0)^2$ replaced by $[u(0)/u(R_*)]^2$, where $P(B_{R_*})=P(E^*)$.
Moreover, for each $c>0$, the ball of perimeter $c$ uniquely maximises
$\widetilde\lambda_1^\alpha(E)$ under the constraint $P(E)\le c$, up to
translations and sets of measure zero. In particular, every maximiser
satisfies $P(E)=c$.
\end{corollary}

\begin{proof}
If $\widetilde\lambda_1^\alpha(E)=-\infty$ there is nothing to prove, and we
may thus assume that $\widetilde\lambda_1^\alpha(E)>-A$ for some $A>0$.
By~\cite[Lemma~4.1]{BFNT}, $E$ then coincides up to a set of measure zero
with a finite union of bounded sets of finite perimeter, and we take this
bounded union as the representative of $E$. This does not change $|E|$,
$\partial^*E$, $P(E)$ or $\widetilde\lambda_1^\alpha(E)$.

We now repeat the construction of Section~\ref{sec:transfer}, with $E$ in
place of $\Omega$. By Proposition~\ref{prop:hull}, the hull $D=E^*$ is a
bounded open maximal volume solution of the least area problem with
obstacle $E$, and in particular $P(D)\le P(E)$. We define $r=R_*$ by
$P(B_{R_*})=P(D)$, so that $r\le R$, and set $m_0=u(0)/u(r)$,
$\delta=\operatorname{dist}(\,\cdot\,,D^c)$ and $v=u((r-\delta)_+)/u(r)$, as
in~\eqref{eq:trial}. Any point outside $\overline D$ has a neighbourhood
in which $E$ is null, and thus cannot belong to $\partial^*E$. Hence
$\partial^*E\subseteq\overline D$ and, since also $|E\setminus D|=0$,
multiplying $v$ by a cut-off function equal to one near $\overline D$
yields an admissible function in~\eqref{eq:relaxed} with the same
integrals over $E$ and $\partial^*E$. For instance, we may choose $L>0$
such that $\overline D\subset B_L(0)$ and take
$\eta\in C_c^\infty(B_{2L}(0))$ with $0\le\eta\le1$ and $\eta\equiv1$ on
$B_L(0)$, and then $\widetilde v=\eta v\in H^1(\mathbb R^d)$.

For the transfer estimate we use the uncut function $v$.
Applying~\eqref{eq:general-transfer} with $H=D$ and $a=v^2-m_0^2$ gives
\[
 P(D)+m_0^2(P(E)-P(D))
 \le \int_{\partial^*E}v^2\,\mathrm d\mathcal H^{d-1}
       +\int_{D\setminus E}|\nabla(v^2)|\,\mathrm dx ,
\]
which replaces~\eqref{eq:tr-weight}. The proof of
Lemma~\ref{lem:tr-hullenergy} used only the properties of the hull
established in Section~\ref{sec:hull}, and so the lemma also applies to
$D$, while~\eqref{eq:tr-loss} holds on $D\setminus E$ by the same pointwise
inequality. Consequently,~\eqref{eq:shifted-final} holds with $E$ and
$\partial^*E$ in place of $\Omega$ and $\partial\Omega$, and using
$\widetilde v$ in~\eqref{eq:relaxed} we obtain the refined estimate, and
hence the stated bound, exactly as in the proof of
Theorem~\ref{thm:main}.

Finally, let $P(E)\le c=P(B_{R_c})$. Since $R\le R_c$, we have
\[
 \widetilde\lambda_1^\alpha(E)\le\lambda_1^\alpha(B_R)
 \le\lambda_1^\alpha(B_{R_c}).
\]
If $P(E)<c$, then $R<R_c$, and the second inequality is strict by
Lemma~\ref{lemma:ball}. If $P(E)=c$ and $E$ differs from every translate
of $B_{R_c}$ by a set of positive measure, then $|E|<|B_R|$ by the
isoperimetric inequality, and the first inequality is strict by the
estimate just proved. Thus every maximiser satisfies $P(E)=c$, and $B_{R_c}$
is the unique maximiser, up to translations and modifications on sets of
measure zero.
\end{proof}

\section{Quantitative consequences}
\label{sec:consequences}

In this section we derive two consequences of the quantitative estimate
in Corollary~\ref{cor:relaxed-perimeter}, namely, its explicit form at weak
coupling and a stability estimate in terms of the Fraenkel asymmetry. Throughout this section
$E$ is a set as in Corollary~\ref{cor:relaxed-perimeter}, $R$ is defined by
$P(B_R)=P(E)$, and we write
\[
 \mathcal D_\alpha(E)=\lambda_1^\alpha(B_R)-\widetilde\lambda_1^\alpha(E)
\]
for the eigenvalue deficit. For bounded Lipschitz open sets, the same
statements hold with the usual first Robin eigenvalue.

\subsection{A uniform estimate at weak coupling}
A change of variables in~\eqref{eq:relaxed} shows that
$\widetilde\lambda_1^\alpha(LE)=L^{-2}\widetilde\lambda_1^{L\alpha}(E)$ for
$L>0$, and so $\beta R$ is the natural dimensionless parameter. We now show
that the coefficient in~\eqref{eq:quantitative} behaves like $d\beta/R$ as
this parameter tends to zero.

\begin{corollary}\label{cor:weak}
As $\beta R\downarrow0$,
\begin{equation}\label{eq:weak}
 C_{\alpha,R}=(k^2-\alpha^2)u(0)^2
 =\frac{d\beta}{R}\bigl(1+O_d(\beta R)\bigr).
\end{equation}
In particular, there exists $\varepsilon_d>0$ such that, for
$0<\beta R\le\varepsilon_d$,
\[
 \mathcal D_\alpha(E)\ge
 \frac{d\beta}{2R}\left(\frac{|B_R|}{|E|}-1\right).
\]
\end{corollary}

\begin{proof}
Writing $z=kR$, it follows from~\eqref{eq:radial-representation} that
$\beta R=z\ell(z)$ and, since the right-hand side increases strictly from
zero, $z$ tends to zero together with $\beta R$. By symmetry, all odd
moments of $\omega_1$ with respect to $\sigma$ vanish, while
$\int\omega_1^2\,\mathrm d\sigma=1/d$. Expanding~\eqref{eq:moment} around
zero thus gives
\[
 M(z)=1+\frac{z^2}{2d}+O_d(z^4)\qquad\text{and}\qquad
 \ell(z)=\frac zd+O_d(z^3),
\]
so that $\beta R=z^2/d+O_d(z^4)$, that is, $z^2=d\beta R(1+O_d(\beta R))$.
Hence
\[
 k^2-\beta^2=\frac{z^2}{R^2}-\beta^2=\frac{d\beta}{R}(1+O_d(\beta R))
 \qquad\text{and}\qquad
 u(0)^2=M(z)^{-2}=1+O_d(\beta R),
\]
which proves~\eqref{eq:weak}. Choosing $\varepsilon_d$ such that the
relative error is at most $1/2$, the second statement now follows from
Corollary~\ref{cor:relaxed-perimeter}. Note also that
$m_0^2=M(kr)^{-2}=1+O_d(\beta R)$ uniformly for $0<r\le R$, and so the same
expansion holds for $C_*$ whenever $R_*$ is defined.
\end{proof}

\subsection{Stability in measure}
Let $\rho$ be the radius of the ball with the same volume as $E$. The
Fraenkel asymmetry of $E$ is defined by
\[
 \mathcal A(E)=\inf_{y\in\mathbb R^d}
       \frac{|E\mathbin{\triangle}(y+B_\rho)|}{|E|} ,
\]
and the quantitative isoperimetric inequality of Fusco, Maggi and
Pratelli~\cite{FMP} states that there exists a constant $\kappa_d>0$,
depending only on $d$, such that
\begin{equation}\label{eq:FMP}
 \frac{P(E)}{P(B_\rho)}\ge1+\kappa_d\,\mathcal A(E)^2 .
\end{equation}
Combining this with Corollary~\ref{cor:relaxed-perimeter} yields the
following stability estimate. Note that the asymmetry is measured with
respect to balls of radius $\rho$, while the eigenvalue is compared with
that of the ball of radius $R$.

\begin{corollary}\label{cor:stability}
There exists a constant $c_d>0$, depending only on $d$, such that
\[
 \mathcal D_\alpha(E)\ge c_d C_{\alpha,R}\,\mathcal A(E)^2 .
\]
If $E$ has a bounded representative, $C_{\alpha,R}$ may be replaced
by~$C_*$.
\end{corollary}

\begin{proof}
Set $\gamma=d/(d-1)$. Since $P(E)=P(B_R)$, we have
$|B_R|/|E|=(R/\rho)^d=(P(E)/P(B_\rho))^\gamma$, and~\eqref{eq:FMP},
together with Bernoulli's inequality, yields
\[
 \frac{|B_R|}{|E|}-1
 \ge (1+\kappa_d\mathcal A(E)^2)^\gamma-1
 \ge\gamma\kappa_d\mathcal A(E)^2 .
\]
The result now follows from Corollary~\ref{cor:relaxed-perimeter}, with
$c_d=\gamma\kappa_d$.
\end{proof}

\section{Proof of Corollary~\ref{cor:bareket-weak} and fixed-volume stability}
\label{sec:bareket}

We shall now use the quantitative estimate in Theorem~\ref{thm:main} to
prove Corollary~\ref{cor:bareket-weak}. As was pointed out in the
Introduction, the latter does not follow directly from the former since,
if $|\Omega|=|B_\rho|$ and $\Omega$ is not a ball, the ball $B_R$ with
the same perimeter as $\Omega$ is strictly larger than $B_\rho$ and, by
Lemma~\ref{lemma:ball}, $\lambda_1^\alpha(B_R)>\lambda_1^\alpha(B_\rho)$.
The idea is to show that, for small values of $|\alpha|\rho$, this
increase is more than compensated by the volume-deficit term
in~\eqref{eq:quantitative}, at least for sets which are close to being
isoperimetric. For the remaining sets, the bound given by the constant
test function is already sufficient. To this end, we need an upper bound
for the growth of the ball eigenvalue $s\mapsto\lambda_1^\alpha(B_s)$,
together with an explicit lower bound for the coefficient
in~\eqref{eq:quantitative}. Both are given in the following lemma.

\begin{lemma}\label{lem:ball-shift}
Let $d\ge2$, $\alpha=-\beta<0$, and $0<\rho<R$. For each $s>0$, write
$\lambda_1^\alpha(B_s)=-k_s^2$ with $k_s>0$ and let $u_s$ denote the
positive radial first eigenfunction on $B_s$ normalised by $u_s(s)=1$.
Then
\begin{equation}\label{eq:ball-shift}
 \lambda_1^\alpha(B_R)-\lambda_1^\alpha(B_\rho)
 <\frac{d\beta}{R\,u_\rho(0)^2}\left(\frac{R}{\rho}-1\right),
\end{equation}
and for every $s>0$,
\begin{equation}\label{eq:c-lower-explicit}
 k_s^2>\frac{d\beta}{s},\qquad
 u_s(0)\ge e^{-\beta s},\qquad
 (k_s^2-\alpha^2)u_s(0)^2
 >\frac{d\beta}{s}\left(1-\frac{\beta s}{d}\right)e^{-2\beta s}.
\end{equation}
\end{lemma}

\begin{proof}
To prove~\eqref{eq:ball-shift}, we use the eigenfunction of $B_\rho$,
rescaled to $B_R$, as a test function for $\lambda_1^\alpha(B_R)$. More
precisely, let $\psi(x)=u_\rho\bigl((\rho/R)x\bigr)$ for $x\in B_R$. The
change of variables $z=(\rho/R)x$ yields
\[
 \int_{B_R}\psi^2\,\mathrm dx
 =\left(\frac{R}{\rho}\right)^d\int_{B_\rho}u_\rho^2\,\mathrm dz,\qquad
 \int_{B_R}|\nabla\psi|^2\,\mathrm dx
 =\left(\frac{R}{\rho}\right)^{d-2}\int_{B_\rho}|\nabla u_\rho|^2\,\mathrm dz,
\]
while, since $u_\rho=1$ on $\partial B_\rho$, we also have
$\int_{\partial B_R}\psi^2\,\mathrm dS=(R/\rho)^{d-1}P(B_\rho)$.
Inserting $\psi$ in the Rayleigh quotient for $\lambda_1^\alpha(B_R)$
and subtracting the corresponding identity for $u_\rho$ on $B_\rho$, we
thus obtain
\[
 \lambda_1^\alpha(B_R)-\lambda_1^\alpha(B_\rho)
 \le\frac{\bigl[(\rho/R)^2-1\bigr]\displaystyle\int_{B_\rho}|\nabla u_\rho|^2\,\mathrm dz
          +\beta\left(1-\frac{\rho}{R}\right)P(B_\rho)}
         {\displaystyle\int_{B_\rho}u_\rho^2\,\mathrm dz}.
\]
By Lemma~\ref{lemma:ball}, $u_\rho$ is strictly increasing on
$(0,\rho]$, so that $\int_{B_\rho}|\nabla u_\rho|^2\,\mathrm dz>0$ and
$\int_{B_\rho}u_\rho^2\,\mathrm dz>u_\rho(0)^2|B_\rho|$. Since $R>\rho$,
the first term in the numerator is negative and may be dropped,
and~\eqref{eq:ball-shift} now follows from $P(B_\rho)/|B_\rho|=d/\rho$.

We now turn to~\eqref{eq:c-lower-explicit}. The constant function
$w\equiv1$ is not a multiple of $u_s$, and so the ground state
identity~\eqref{eq:ground-state} on $B_s$ gives
\[
 -k_s^2=\lambda_1^\alpha(B_s)<\frac{\alpha P(B_s)}{|B_s|}=-\frac{d\beta}{s},
\]
which is the first inequality. To obtain the second, we integrate the
bound $u_s'/u_s\le\beta$ given by~\eqref{eq:ball-log-bound} over
$[0,s]$ and, since $u_s(s)=1$, we are led to
$\log\bigl(1/u_s(0)\bigr)\le\beta s$, as desired. Finally, when
$\beta s<d$ the last inequality in~\eqref{eq:c-lower-explicit} follows
by combining the first two, while for $\beta s\ge d$ its right-hand side
is nonpositive and there is nothing to prove, since
$(k_s^2-\alpha^2)u_s(0)^2>0$ by Lemma~\ref{lemma:ball}.
\end{proof}

\begin{proof}[Proof of Corollary~\ref{cor:bareket-weak}]
Since the argument applies equally well to sets of finite perimeter, we
shall prove the result directly in the relaxed setting of
Corollary~\ref{cor:relaxed-perimeter}. Let then $E\subset\mathbb R^d$
be a set of finite perimeter with $|E|=|B_\rho|$, where $\rho>0$, and
assume that $0<\beta\rho\le1/10$. Let $R>0$ be such that $P(B_R)=P(E)$
and put $\tau=R/\rho$. By the isoperimetric inequality we have
$P(E)\ge P(B_\rho)$, that is, $\tau\ge1$.

If $\widetilde\lambda_1^\alpha(E)=-\infty$ there is nothing to prove,
since $P(E)$ is finite. We may thus assume that
$\widetilde\lambda_1^\alpha(E)>-\infty$, in which case,
by~\cite[Lemma~4.1]{BFNT}, $E$ coincides up to a set of measure zero
with a finite union of bounded sets of finite perimeter. Replacing $E$
by this bounded representative does not change $|E|$, $\partial^*E$,
$P(E)$ or $\widetilde\lambda_1^\alpha(E)$, and so we may assume that
$E\subset B_L(0)$ for some $L>0$, whence
$\partial^*E\subset\overline B_L(0)$. We now take as test function in
the relaxed quotient a function $\eta\in C_c^\infty(B_{2L}(0))$ with
$\eta\equiv1$ on $B_{3L/2}(0)$ -- this plays here the role of the
constant test function used in the Introduction -- to obtain
\begin{equation}\label{eq:relaxed-const-bound}
 \widetilde\lambda_1^\alpha(E)\le\frac{\alpha P(E)}{|E|}
 =-\frac{\beta P(B_R)}{|B_\rho|}
 =-\frac{d\beta}{\rho}\tau^{d-1}.
\end{equation}

If $\tau=1$, then $P(E)=P(B_\rho)$ and, by the equality case of the
isoperimetric inequality, $E$ coincides up to a set of measure zero with
a translate of $B_\rho$. Both sides of~\eqref{eq:bareket-quantitative}
then vanish. We shall thus assume from now on that $\tau>1$, and
consider two cases according to the size of the isoperimetric ratio
$P(E)/P(B_\rho)=\tau^{d-1}$. When this ratio is large, the
bound~\eqref{eq:relaxed-const-bound} is already sufficient, while when
it is close to one the radius $R$ is close to $\rho$, and we may combine
Corollary~\ref{cor:relaxed-perimeter} with Lemma~\ref{lem:ball-shift}.

\medskip
\noindent\emph{Case~1: $\tau^{d-1}\ge 1+2\beta\rho/d$.}
Applying~\eqref{k2-alpha2} on $B_\rho$, we have
$\lambda_1^\alpha(B_\rho)=-k_\rho^2\ge -d\beta/\rho-\beta^2$, and
subtracting~\eqref{eq:relaxed-const-bound} yields
\[
 \lambda_1^\alpha(B_\rho)-\widetilde\lambda_1^\alpha(E)
 \ge\frac{d\beta}{\rho}\left(\tau^{d-1}-1-\frac{\beta\rho}{d}\right)
 \ge\frac{d\beta}{2\rho}(\tau^{d-1}-1)
 =\frac{d\beta}{2\rho}\left(\frac{P(E)}{P(B_\rho)}-1\right),
\]
where the second inequality is equivalent to the condition defining
this case. We thus obtain~\eqref{eq:bareket-quantitative} with the
factor $1/4$ replaced by $1/2$.

\medskip
\noindent\emph{Case~2: $1<\tau^{d-1}<1+2\beta\rho/d$.}
Since $d\ge2$ and $\beta\rho\le1/10$, we now have
$1<\tau\le\tau^{d-1}<1+\beta\rho\le11/10$, and so
$\beta R=\tau\beta\rho<11/100$. We use
Corollary~\ref{cor:relaxed-perimeter}, together with
$|B_R|/|E|=\tau^d$, to estimate
$\lambda_1^\alpha(B_R)-\widetilde\lambda_1^\alpha(E)$ from below,
and~\eqref{eq:ball-shift} to estimate
$\lambda_1^\alpha(B_R)-\lambda_1^\alpha(B_\rho)$ from above. This gives
\begin{align*}
 \lambda_1^\alpha(B_\rho)-\widetilde\lambda_1^\alpha(E)
 &=\bigl(\lambda_1^\alpha(B_R)-\widetilde\lambda_1^\alpha(E)\bigr)
   -\bigl(\lambda_1^\alpha(B_R)-\lambda_1^\alpha(B_\rho)\bigr)\\
 &>(k_R^2-\alpha^2)u_R(0)^2(\tau^d-1)
   -\frac{d\beta}{R\,u_\rho(0)^2}(\tau-1).
\end{align*}
In order to compare the two terms on the right-hand side, we now write
both in terms of $\tau^{d-1}-1$. On the one hand, Bernoulli's inequality
with exponent $\gamma=d/(d-1)$ gives
$\tau^d-1=(\tau^{d-1})^\gamma-1\ge\gamma(\tau^{d-1}-1)$, while on the
other hand $\tau^{d-1}-1=(\tau-1)\sum_{j=0}^{d-2}\tau^j\ge(d-1)(\tau-1)$.
Using these two inequalities together with~\eqref{eq:c-lower-explicit}
for $s=R$ and $s=\rho$, and recalling that $R=\tau\rho$, we obtain
\[
 \lambda_1^\alpha(B_\rho)-\widetilde\lambda_1^\alpha(E)
 >\frac{d\beta}{\rho}(\tau^{d-1}-1)\,Q,
 \qquad\text{where}\qquad
 Q=\frac{(d-\beta R)e^{-2\beta R}-e^{2\beta\rho}}{(d-1)\tau},
\]
and it remains to show that $Q>1/4$. To this end, note that
\[
 \frac{(d-\beta R)e^{-2\beta R}-e^{2\beta\rho}}{d-1}
 =e^{-2\beta R}-\frac{e^{2\beta\rho}-(1-\beta R)e^{-2\beta R}}{d-1},
\]
where the numerator of the last fraction is positive, since
$e^{2\beta\rho}>1>(1-\beta R)e^{-2\beta R}$. As $d-1\ge1$, the
right-hand side is thus bounded from below by its value for $d=2$,
namely, $(2-\beta R)e^{-2\beta R}-e^{2\beta\rho}$. Using now
$\tau<11/10$, $\beta R<11/100$ and $\beta\rho\le1/10$, we finally obtain
\[
 Q>\frac{10}{11}\bigl(1.89\,e^{-0.22}-e^{0.20}\bigr)
  >\frac{10}{11}\bigl(1.89\times0.802-1.222\bigr)>\frac14,
\]
where we used $e^{-0.22}>1-0.22+0.22^2/2-0.22^3/6>0.802$ and
$e^{0.20}<1+0.20+0.20^2/(2-0.40/3)<1.222$.

Combining the two cases proves~\eqref{eq:bareket-quantitative} for
$\widetilde\lambda_1^\alpha(E)$. Moreover, when $\tau>1$ then~\eqref{eq:bareket-quantitative} is strict, since Case 1 gives the factor $1/2$ and Case 2 gives a factor $Q > 1/4.$ The right-hand side of~\eqref{eq:bareket-quantitative} is positive, so that
$\widetilde\lambda_1^\alpha(E)<\lambda_1^\alpha(B_\rho)$. Equality thus
forces $\tau=1$, in which case $E$ coincides with a translate of $B_\rho$
up to a set of measure zero, while the converse follows from translation
invariance. Finally, if $\Omega$ is a bounded Lipschitz open set with
$|\Omega|=|B_\rho|$, then
$\widetilde\lambda_1^\alpha(\Omega)=\lambda_1^\alpha(\Omega)$ and, as in
the proof of Theorem~\ref{thm:main},
$|\Omega\mathbin{\triangle}(x_0+B_\rho)|=0$ implies $\Omega=x_0+B_\rho$,
since $\Omega=\operatorname{int}(\overline\Omega)$.
\end{proof}

As in Corollary~\ref{cor:stability}, the deficit estimate in
Corollary~\ref{cor:bareket-weak} also yields stability in terms of the
Fraenkel asymmetry, the difference being that both the eigenvalue and
the asymmetry are now compared with the same ball $B_\rho$.

\begin{corollary}\label{cor:bareket-stability}
Let $d\ge2$, and let $E\subset\mathbb R^d$ have finite perimeter and
$|E|=|B_\rho|$ with $\rho>0$. Then, with $\kappa_d$ as
in~\eqref{eq:FMP}, for every $\alpha<0$ satisfying $-\alpha\rho\le1/10$,
\[
 \lambda_1^\alpha(B_\rho)-\widetilde\lambda_1^\alpha(E)
 \ge\frac{d\kappa_d|\alpha|}{4\rho}\,\mathcal A(E)^2.
\]
\end{corollary}

\begin{proof}
It suffices to combine~\eqref{eq:bareket-quantitative} with the
quantitative isoperimetric inequality~\eqref{eq:FMP}.
\end{proof}

\begin{remark}\label{rem:bareket-sharp}
The values $1/10$ and $1/4$ in Corollary~\ref{cor:bareket-weak} are by
no means optimal, and the argument above may be pushed in two
directions. On the one hand, if the two cases in the proof are split at
$\tau^{d-1}=1+\beta\rho/d$ instead of $1+2\beta\rho/d$, with the split
point now included in Case~2, the lower bound
$(d\beta/\rho)(\tau^{d-1}-1-\beta\rho/d)$ obtained in Case~1 remains
positive, while in Case~2 we have $\tau\le1+\beta\rho/2$ and $Q$ remains
positive as long as $\beta\rho\le1/8$. Thus strict maximality, that is,
$\widetilde\lambda_1^\alpha(E)<\lambda_1^\alpha(B_\rho)$ for every $E$
differing in measure from every translate of $B_\rho$, persists in the
slightly wider range $0<-\alpha\rho\le1/8$, in every dimension $d\ge2$.
On the other hand, if we split at $\tau^{d-1}=1+\sqrt{\beta\rho}/d$, the
term $\beta\rho/d$ in Case~1 is at most
$\sqrt{\beta\rho}\,(\tau^{d-1}-1)$, while in Case~2 we have
$\tau=1+O(\sqrt{\beta\rho})$, and thus $Q\ge1-O(\sqrt{\beta\rho})$. As
$|\alpha|\rho\to0$, the factor $1/4$ in~\eqref{eq:bareket-quantitative}
may therefore be replaced by $1-O(\sqrt{|\alpha|\rho})$, uniformly over
all sets of finite perimeter with volume $|B_\rho|$, and the resulting
leading constant $d|\alpha|/\rho$ is asymptotically sharp. Indeed, if
$\Omega$ is a fixed connected bounded Lipschitz open set with
$|\Omega|=|B_\rho|$, first-order perturbation of the simple Neumann
eigenvalue $0$ yields
\[
 \lambda_1^\alpha(B_\rho)-\lambda_1^\alpha(\Omega)
 =\frac{d|\alpha|}{\rho}\left(\frac{P(\Omega)}{P(B_\rho)}-1\right)
  +O_\Omega(\alpha^2)
 \qquad\text{as }\alpha\uparrow0,
\]
and it suffices to choose $\Omega$ with $P(\Omega)>P(B_\rho)$.
\end{remark}

\appendix
\section{Curvature proof of the inner parallel estimate}\label{sec:curvature}

In this appendix we give a second proof of Proposition~\ref{prop:inner},
in which the capacitary Brunn--Minkowski inequality is replaced by the
extended Minkowski inequality of Agostiniani, Fogagnolo and
Mazzieri~\cite{AFM}, applied to smooth level sets of a mollification of
$\delta$. The proof uses only the properties of the hull established in
Lemma~\ref{lem:hull-erosion} and the coarea
identity~\eqref{eq:hull-weighted-coarea}, and in particular no regularity
of $\partial\Omega^*$ is needed. The idea is to show that the perimeter
$A(t)$ of the inner parallel sets satisfies the differential inequality
$-A'\ge G_d(A)$ in the sense of measures, where $G_d$ is defined
in~\eqref{eq:Gd} below, and then to integrate this inequality. For balls,
this inequality becomes an equality.

\subsection*{Superharmonicity of the distance function.}
We begin by showing that $\delta$ is superharmonic in $\Omega^*$. Let
$0\le\psi\in C_c^\infty(\Omega^*)$, extended by zero to $\mathbb R^d$. For
$h>0$ and $t>0$, the set $\{\delta+h\psi>t\}$ contains $\Omega_t^*$ and
has finite perimeter for almost every $t$. Since $\Omega_t^*$ is outward
minimising by Lemma~\ref{lem:hull-erosion}, the coarea formula yields
\[
 \int_{\mathbb R^d}|\nabla\delta+h\nabla\psi|\,\mathrm dx
 \ge \int_0^\infty A(t)\,\mathrm dt
 =\int_{\mathbb R^d}|\nabla\delta|\,\mathrm dx .
\]
The difference quotients $(|\nabla\delta+h\nabla\psi|-|\nabla\delta|)/h$
are bounded in absolute value by $|\nabla\psi|$ and, since
$|\nabla\delta|=1$ almost everywhere in $\Omega^*$, they converge almost
everywhere to $\nabla\delta\cdot\nabla\psi$ as $h\downarrow0$. Dominated
convergence thus gives
\[
 \langle-\Delta\delta,\psi\rangle
 =\int_{\Omega^*}\nabla\delta\cdot\nabla\psi\,\mathrm dx\ge0 .
\]

\subsection*{Curvature of smooth level sets.}
For a bounded open set $U$ with smooth boundary, we write $m(U)$ for the
least perimeter of a bounded set containing $U$, and $H$ for the sum of
the principal curvatures of $\partial U$. We set $G_d(0)=0$ and
\begin{equation}\label{eq:Gd}
 G_d(y)=(d-1)s_d^{1/(d-1)}y^{(d-2)/(d-1)}
 \quad (y>0),
\end{equation}
and note that $G_d$ is nondecreasing on $[0,\infty)$. For $d\ge3$, the
extended Minkowski inequality~\cite[Theorem~1.1]{AFM}, together with the
identification $m(U)=P(U^*)$ from~\cite{FM}, gives
\begin{equation}\label{eq:curvature-minkowski}
 G_d(m(U))\le\int_{\partial U}|H|\,\mathrm dS .
\end{equation}
This inequality also holds for $d=2$. Indeed, both sides vanish if $U$ is
empty while, if $U$ is nonempty, every unit vector occurs as the outward
normal at a point of $\partial U$ where the corresponding linear functional
attains its maximum on $\overline U$. The normal map thus covers the unit
circle and, since its speed with respect to arclength is $|H|$, the
right-hand side is at least $2\pi=G_2(m(U))$.

Let $\eta\in C_c^\infty(B_1)$ be nonnegative and radial, with integral one,
and set $\eta_\varepsilon(x)=\varepsilon^{-d}\eta(x/\varepsilon)$. The
mollified distance $\delta_\varepsilon=\eta_\varepsilon*\delta$ satisfies
\[
 \|\delta_\varepsilon-\delta\|_\infty\le\varepsilon
 \qquad\text{and}\qquad |\nabla\delta_\varepsilon|\le1 .
\]
At points where $\nabla\delta_\varepsilon\neq0$ we write
$e_\varepsilon=\nabla\delta_\varepsilon/|\nabla\delta_\varepsilon|$, while at
critical points we let $e_\varepsilon$ be a fixed unit vector, and we
define
\[
 N_\varepsilon=D^2\delta_\varepsilon[e_\varepsilon,e_\varepsilon]
 \qquad\text{and}\qquad T_\varepsilon=\Delta\delta_\varepsilon-N_\varepsilon .
\]
At a regular point, $T_\varepsilon$ is the trace of the Hessian of
$\delta_\varepsilon$ in the directions tangent to the level set and, since
the outward normal to the superlevel set is $-e_\varepsilon$, the sum of
the principal curvatures of the level set satisfies
$|H|=|T_\varepsilon|/|\nabla\delta_\varepsilon|$.

\subsection*{An estimate for the tangential trace.}
Fix a compact set $K\subset\Omega^*$. By superharmonicity, we have
$-\Delta\delta_\varepsilon\ge0$ on $K$ for all sufficiently small
$\varepsilon$. We claim that, on $K$,
\begin{equation}\label{eq:curvature-error}
 |T_\varepsilon|\le-\Delta\delta_\varepsilon+b_\varepsilon,
 \qquad b_\varepsilon=(N_\varepsilon)_++2(T_\varepsilon)_+,
 \qquad \|b_\varepsilon\|_{L^1(K)}\longrightarrow0 .
\end{equation}
The pointwise inequality follows from $|T|=-T+2T_+$ and
$-T_\varepsilon=-\Delta\delta_\varepsilon+N_\varepsilon$. To control the
error term, choose $a>0$ such that $4a<\operatorname{dist}(K,(\Omega^*)^c)$.
For $x\in K$ and $y\in(\Omega^*)^c$, the Hessian of $z\mapsto|z-y|$ is
bounded from above by $(2a)^{-1}I$ on $B_{2a}(x)$, and so subtracting
$|z|^2/(4a)$ makes all these functions concave there. Their infimum over
$y$, which is $\delta(z)-|z|^2/(4a)$, is thus also concave on $B_{2a}(x)$,
that is, $\delta$ is locally semiconcave in $\Omega^*$. It follows that
$D^2\delta_\varepsilon\le(2a)^{-1}I$ on $K$ for $\varepsilon<a$, and in
particular $0\le b_\varepsilon\le(2d-1)/(2a)$ there.

By Alexandrov's theorem~\cite[Theorem~2.3.1(i)]{CS}, for almost every
$x\in\Omega^*$ there exist a unit vector $e=\nabla\delta(x)$ and a symmetric
matrix $M$ such that
\[
 \delta(x+\xi)=\delta(x)+e\cdot\xi+\tfrac12 M[\xi,\xi]+o(|\xi|^2)
 \qquad(\xi\to0).
\]
At such points we have $\nabla\delta_\varepsilon(x)\to e$ and
$D^2\delta_\varepsilon(x)\to M$, since the remainder is $o(\varepsilon^2)$
uniformly for $|\xi|\le\varepsilon$, while the $L^1$ norms of the first and
second derivatives of $\eta_\varepsilon$ are $O(\varepsilon^{-1})$ and
$O(\varepsilon^{-2})$, respectively. In particular, $\operatorname{tr}M\le0$.
On the other hand,~\eqref{eq:segment} gives $\delta(x-se)=\delta(x)-s$ for
small $s>0$, and hence $M[e,e]=0$. As $e_\varepsilon(x)\to e$, we obtain
$N_\varepsilon(x)\to0$ and $T_\varepsilon(x)\to\operatorname{tr}M\le0$, so
that $b_\varepsilon\to0$ almost everywhere in $K$, and dominated
convergence proves~\eqref{eq:curvature-error}.

\subsection*{The derivative of the perimeter.}
We now show that the distributional derivative of $A$ satisfies
\begin{equation}\label{eq:curvature-derivative}
 -DA\ge G_d(A(t))\,\mathrm dt
 \quad\text{as measures on }(0,\infty).
\end{equation}
Fix $0\le\phi\in C_c^\infty((0,\infty))$, extended by zero, and choose $c>0$
such that $\operatorname{supp}\phi\subset(c,\infty)$. For $\varepsilon<c/2$,
both $\phi(\delta_\varepsilon)$ and $\phi'(\delta_\varepsilon)$ are then
supported in the compact set $K=\{\delta\ge c/2\}\subset\Omega^*$.

By Sard's theorem, almost every $t>0$ is a regular value of
$\delta_\varepsilon$, in which case $U_{\varepsilon,t}=\{\delta_\varepsilon>t\}$
is either empty or a bounded open set with smooth boundary. Since
$\Omega^*_{t+\varepsilon}\subseteq U_{\varepsilon,t}$, outward minimality
gives $A(t+\varepsilon)\le m(U_{\varepsilon,t})$. Using the monotonicity of
$G_d$, inequality~\eqref{eq:curvature-minkowski} and the coarea formula on
the set of regular points of $\delta_\varepsilon$, we obtain
\begin{align*}
 \int_0^\infty \phi(t)G_d(A(t+\varepsilon))\,\mathrm dt
 &\le\int_{\{\nabla\delta_\varepsilon\ne0\}}
       \phi(\delta_\varepsilon)|T_\varepsilon|\,\mathrm dx\\
 &\le\int_{\mathbb R^d}\phi(\delta_\varepsilon)
       (-\Delta\delta_\varepsilon)\,\mathrm dx
       +\|\phi\|_\infty\|b_\varepsilon\|_{L^1(K)}\\
 &=\int_{\mathbb R^d}\phi'(\delta_\varepsilon)
       |\nabla\delta_\varepsilon|^2\,\mathrm dx+o(1),
\end{align*}
where in the second line we used~\eqref{eq:curvature-error} together with
the nonnegativity of $-\Delta\delta_\varepsilon$ on $K$, which allows us to
include the critical points, and the last line follows by integration by
parts.

We now let $\varepsilon$ tend to zero. By right continuity and
monotonicity of $A$, we have $G_d(A(t+\varepsilon))\to G_d(A(t))$ for
every $t$, also when $d=2$, since a positive value of $A(t)$ remains
positive immediately to the right of $t$, while a zero value remains zero.
Since $\nabla\delta_\varepsilon\to\nabla\delta$ almost everywhere,
dominated convergence and~\eqref{eq:hull-weighted-coarea} then yield
\[
 \int_0^\infty\phi(t)G_d(A(t))\,\mathrm dt
 \le\int_{\Omega^*}\phi'(\delta)\,\mathrm dx
 =\int_0^\infty\phi'(t)A(t)\,\mathrm dt ,
\]
which is~\eqref{eq:curvature-derivative}.

\subsection*{Integration of the differential inequality.}
Fix $t>0$ with $A(t)>0$ and put $F=A^{1/(d-1)}$. Since $A$ is
nonincreasing, we have $A\ge A(t)>0$ on $[0,t]$, and the absolutely
continuous part of~\eqref{eq:curvature-derivative}, together with the
chain rule, gives, almost everywhere in $(0,t)$,
\[
 F'=\frac{A'}{(d-1)A^{(d-2)/(d-1)}}
 \le-\frac{G_d(A)}{(d-1)A^{(d-2)/(d-1)}}=-s_d^{1/(d-1)}.
\]
As $F$ is nonincreasing, the singular part of $DF$ is nonpositive, and
right continuity thus gives, for $0<s<t$,
\[
 F(t)-F(s)=DF((s,t])\le\int_s^t F'(\tau)\,\mathrm d\tau
 \le-s_d^{1/(d-1)}(t-s).
\]
Letting $s\downarrow0$ and using $A(0)=s_dR_*^{d-1}$, we obtain
$0<F(t)\le s_d^{1/(d-1)}(R_*-t)$, which proves
$A(t)\le s_d(R_*-t)_+^{d-1}$, the cases $A(t)=0$ and $t=0$ being
immediate. In particular, $\Omega^*_{R_*}$ has zero perimeter, and hence
zero volume by the isoperimetric inequality. Since it is open, it must be
empty, and thus $\delta\le R_*$. Finally, if $\Omega^*$ is a ball, its
nonempty inner parallel sets are concentric balls of radius $R_*-t$, and
equality holds at every depth.

\subsection*{Acknowledgements:} The research of Guowei Dai was supported by the National Natural Science Foundation of China under Grant No. 12371110. V.Ferone, C. Nitsch and C. Trombetti were supported by Gruppo Nazionale per l'Analisi Matematica, la Probabilità e le loro Applicazioni (GNAMPA) of the Istituto Nazionale di Alta Matematica (INdAM). Pedro Freitas was partially supported by the Funda\c c\~{a}o para a Ci\^{e}ncia e a Tecnologia (Portugal) through project UID/00208/2025. Richard Laugesen's research was supported by a grant from the Simons Foundation (\#964018) and a grant of access to OpenAI models through the ChatGPT for Academic Researchers program.

\bigskip
\noindent\textbf{Conflict of interest and data availability statements.}
\par\medskip
\indent The authors declare no conflict of interest.
This article presents theoretical mathematical results.
No datasets were generated or analysed, so data sharing is not applicable.

\end{document}